\documentclass[12pt]{amsart}
\usepackage[margin=1.1 in]{geometry}
\usepackage{amssymb}
\usepackage{amsmath}
\usepackage{bm}
\usepackage{csquotes}
\usepackage{enumitem}
\usepackage{xcolor}
\usepackage{hyperref}
\usepackage{cite}
\theoremstyle{plain}
\newtheorem{theorem}{Theorem}[section]
\newtheorem{lemma}[theorem]{Lemma}
\newtheorem{proposition}[theorem]{Proposition}
\newtheorem{corollary}[theorem]{Corollary}

\newcommand{\N}{\mathbb{N}}
\newcommand{\Z}{\mathbb{Z}}
\newcommand{\R}{\mathbb{R}}

\theoremstyle{definition}
\newtheorem{definition}[theorem]{Definition}

\newtheorem{remark}[theorem]{Remark}
\newtheorem{example}[theorem]{Example}
\newcommand{\vertiii}[1]{{\left\vert\kern-0.20ex\left\vert\kern-0.20ex\left\vert #1 
    \right\vert\kern-0.20ex\right\vert\kern-0.20ex\right\vert}}
\numberwithin{equation}{section}

\makeatletter
\@namedef{subjclassname@2020}{\textup{2020} Mathematics Subject Classification}
\makeatother

\title{Extension problems for weighted spaces of smooth Whitney jets}
\author{Andreas Debrouwere, Quinten Van Boxstael}
\subjclass[2020]{\emph{Primary.} 26E10, 46E10. \emph{Secondary} 46A04, 46A63.} 
\keywords{Whitney-type extension problems, continuous linear extension operators, weighted spaces of smooth functions, linear topolgical invariants}
\thanks{Q.~Van Boxstael gratefully acknowledges support by the Research Foundation Flanders (FWO) through the FWO PhD-fellowship 1128126N}
\address{A. Debrouwere, Department of Mathematics and Data Science \\ Vrije Universiteit Brussel, Belgium\\ Pleinlaan 2 \\ 1050 Brussels \\ Belgium}
\email{Andreas.Debrouwere@vub.be}

\address{Q.~Van Boxstael,  Department of Mathematics and Data Science \\ Vrije Universiteit Brussel, Belgium\\ Pleinlaan 2 \\ 1050 Brussels \\ Belgium}
\email{Quinten.Van.Boxstael@vub.be}
\begin{document}
\maketitle
\begin{abstract}
  We study extension problems for weighted spaces of smooth Whitney jets on a closed set $F \subsetneq \R^d$  whose formal partial derivatives decay at infinity, the decay being measured by a weight function $w$. We first prove a version of Whitney's extension theorem in this setting. Our main concern is the question of whether the extension can be carried out by a continuous linear operator. We characterize this property in terms of  the linear topological invariant \((DN)\). From this we derive various sufficient geometric conditions  on $F$ for such an extension operator to exist. For certain classes of sets, we obtain a complete  characterization. Our work reveals an intimate connection between  the behavior of $F$ near infinity with respect to $w$ and the existence of continuous linear extension operators.

\end{abstract}
\section{Introduction}
The problem of extending a given function on a closed subset of \(\mathbb{R}^d\) to the whole of \(\mathbb{R}^d\) while preserving certain regularity and/or decay properties is a fundamental problem in analysis that goes back to the seminal work of Whitney \cite{Whitney}. It plays a central role in harmonic analysis \cite[Chapter VI]{Stein} and is a basic tool in PDE theory.

Whitney's celebrated extension theorem \cite{Whitney} states that any $C^m$-Whitney jet, \(m\in\mathbb{N}\cup\{\infty\}\), on a closed set \(F\subsetneq \mathbb{R}^d\)  can be extended to a $C^m$-function on the whole of $\R^d$. If $m \in \N$, this extension can be performed by a continuous linear operator, as follows from Whitney's original construction. In 1961, Mityagin \cite{Mityagin} asked under which geometric conditions on \(F\) this also holds  for $m = \infty$, in which case the Fr\'echet space $\mathcal{E}(F)$ of smooth Whitney jets on $F$ is said to have the extension property. Note that $\mathcal{E}(F)$ does not always have the extension property: take, for example, a proper linear subspace $F$ of $\R^d$.

Seeley \cite{Seeley} showed  in 1964 that $\mathcal{E}(F)$ has the extension property if $F$ is a closed half-space of $\R^d$ (the case $d = 1$ is due to Mityagin \cite{Mityagin} himself). In 1970, Stein \cite{Stein} proved this property for sets \(F\) having \(\operatorname{Lip}^1\)--boundary. His result was later generalized by Bierstone \cite{Bierstone} to closed sets with \(\operatorname{Lip}^{\alpha}\)--boundary for some \(\alpha\in (0,1]\). Much less was known about sets for which the extension property fails: all examples had empty interior.

A major breakthrough came with the work of Tidten \cite{Tidten}. By using the structure theory of Fr\'echet spaces \cite{Meise-Vogt,Vogt Ext^1} he proved that, for $K \subseteq \R^d$ compact,  \(\mathcal{E}(K)\) has the extension property if and only if 
it has the linear topological invariant \((DN)\);  a similar but slightly more complicated characterization holds for unbounded closed sets $F \subsetneq \R^d$.

For the space \(\mathcal{E}(K)\), the property $(DN)$ can be interpreted as a family of Landau--Kolmogorov type inequalities for the smooth Whitney jets on $K$. Using this characterization, he  showed that  \(\mathcal{E}(K)\) does not have the  extension property if 
\begin{equation}
\label{exampleTidten}
K = \{ (x,y) \in \R^2 \mid 0 \leq x \leq 1, 0 \leq y \leq \phi(x) \},
\end{equation}
with $\phi: [0,1] \to [0,\infty)$ a smooth function that is flat at $0$ and positive on $(0,1]$ \cite[Beispiel 2]{Tidten}; this was the first counterexample with non-empty interior. On the positive side, Tidten obtained a general sufficient condition on a closed set $F \subsetneq \R^d$ for  \(\mathcal{E}(F)\) to have the extension property \cite[Satz 4.6]{Tidten}, called the cone condition, which covers Bierstone's result on sets with \(\operatorname{Lip}^{\alpha}\)--boundary. Broadly speaking, it says that \(F\) can be covered by compact subsets that are locally uniformly \(C^{\infty}\)--diffeomorphic to a parabolic cone. Later on,  Tidten's characterization has been used and refined by various authors; we refer to Frerick's work \cite{Frerick} and the references therein.

In this article, we study extension problems in the setting of weighted spaces of  Whitney jets. We are mainly interested in the question about the existence of continuous linear extension operators. 

The motivation for our work primarily stems from the following two results: (i) Stein's extension theorem \cite[p.~181]{Stein} for Sobolev spaces on closed sets with so-called minimally smooth boundary  implies a Whitney-type extension theorem, with continuous linear extension, for the space \(\mathcal{B}(\mathbb{R}^d)\) of smooth functions that are bounded together with all their partial derivatives. See \cite{Shvartsman1,Shvartsman2} and the references therein for other works on Whitney-type extension problems for Sobolev spaces. (ii) In connection with the Laplace transform for tempered distributions,  Vladimirov et al.\ \cite[p.~9-10]{Vladimirov} obtained a Whitney-type extension theorem, again with continuous linear extension, for the Schwartz space $\mathcal{S}(\R^d)$ of rapidly decreasing smooth functions (see also \cite{Prangoski}). They only considered closed sets $F \subsetneq \R^d$ such that the
 closure of the image of $F$ under the Kelvin inversion map $x \mapsto x/|x|^2$ has \(\operatorname{Lip}^{\alpha}\)--boundary.
 While sufficient for their purposes, this condition is rather restrictive.
 Our work unifies and considerably improves these results.

We now give an overview of our main results. Let $w$ be a  non-negative function on $\R^d$ satisfying, for some $A, D > 1$,
 \[
\sup_{\lvert y\rvert\leq 1}w(x+y)\leq Aw(x)+\log D, \qquad \forall x \in \R^d.
    \]
We define \(\mathcal{K}_w(\mathbb{R}^d)\) as the Fr\'echet space consisting of all $f \in  C^{\infty}(\mathbb{R}^d)$ such that
\[
\vertiii{f}_{N,n}=\sup_{x\in\mathbb{R}^d,\lvert \alpha\rvert\leq n}e^{Nw(x)}\lvert \partial^\alpha f(x)\rvert <\infty, \qquad \forall N\geq0,  n \in \N.
\]
These spaces are particular instances of the spaces $K\{M_p\}$ introduced by Gelfand and Shilov \cite[Chapter II, Section 2]{G-S}. Note that $\mathcal{B}(\R^d)$ and $\mathcal{S}(\R^d)$ correspond to $w(x) = 0$ and $w(x) = \log(1+|x|)$, respectively, while we obtain the Hasumi-Silva space $\mathcal{H}(\R^d)$ \cite{Hasumi} of superexponentially decreasing smooth functions by setting $w(x) = |x|$.

Let $F \subsetneq \R^d$ be closed. In Section \ref{weighted Whitney}, we will show that, given a smooth Whitney jet $f = (f^{(\alpha)}) \in \mathcal{E}(F)$, there exists  \(g\in\mathcal{K}_w(\mathbb{R}^d)\) such that \(f^{(\alpha)}=(\partial^{\alpha}g)_{\vert F}\) for all \(\alpha\in\mathbb{N}^d\) if and only if $f$ satisfies the following bounds for all $N\geq 0,n\in\mathbb{N},$
\begin{align}
\label{condintro}
     \|f\|_{N,n}&=\sup_{x\in F,\lvert \alpha\rvert \leq n}e^{Nw(x)}\lvert f^{(\alpha)}(x)\rvert <\infty \\    \nonumber
|f|_{N,n}&=\sup_{\substack{x,y\in F, 0<\lvert x-y\rvert \leq 1 \\ \lvert\alpha\rvert\leq n}} e^{Nw(x)}\frac{\lvert f^{(\alpha)}(x)-\sum_{\lvert\beta\rvert\leq n-\lvert\alpha\rvert}\frac{f^{(\alpha+ \beta)}(y)}{\beta !}(x-y)^{\beta} \rvert}{\lvert x-y\rvert^{n-\lvert\alpha\rvert}}<\infty.
\end{align}
This is a weighted version of the classical Whitney extension theorem. Following Malgrange \cite[Chapter 3, Section 4]{Malgrange}, we first prove a finite-order analogue of this result (based on Whitney's original construction) and then pass to the infinite-order case via  the Mittag-Leffler lemma. 

We write $\mathcal{K}_w(F)$ for the Fr\'echet space consisting of all $f \in  \mathcal{E}(F)$ satisfying the conditions \eqref{condintro} for every $N\geq 0,n\in\mathbb{N}$. The remainder of the paper is dedicated to the problem of when the surjective restriction map $\mathcal{K}_w(\R^d) \to \mathcal{K}_w(F), f \mapsto (\partial^\alpha f_{\mid F}),$ admits a continuous linear right inverse. As before, we say that $\mathcal{K}_w(F)$ has the extension property if this is the case. Our main aim is to investigate how the extension property for $\mathcal{K}_w(F)$  is related to the size of $F$ near infinity with respect to $w$.

The main result of  Section \ref{weighted Mityagin} says that \(\mathcal{K}_w(F)\) has the extension property if and only if it has \((DN)\). The proof is similar to but more complicated than that of Tidten's result \cite[Satz 2.6]{Tidten}. The main difference is that we cannot apply the splitting theorem for nuclear Fr\'echet spaces, as $\mathcal{K}_w(\R^d)$ is not necessarily nuclear;  consider for example \ $\mathcal{B}(\R^d)$. Instead, we use the splitting theorem for $\ell^\infty$-type K\"othe sequence spaces \cite[Theorems 1.8, 3.8 (ii), and 5.1]{Vogt Ext^1}, which requires us to show that the kernel of the restriction map $\mathcal{K}_w(\R^d) \to \mathcal{K}_w(F)$ is isomorphic to such a sequence space.  Inspired by \cite[Corollaries 3.7 and 3.14]{Frerick} and \cite[Satz 4.5]{Tidten}, we also show that it suffices to verify a variant of $(DN)$ involving only certain sup-norms along the boundary of $F$.

As an application of the $(DN)$-characterization,  we prove the following two structural results: (i) \(\mathcal{E}(F)\) has the extension property if \(\mathcal{K}_w(F)\) does. (ii) If $w_1$ and $w_2$ are two weight functions such that, for some $A, D > 1$,
\begin{equation}
\label{condwe}
w_1(x) \leq Aw_2(x) + \log D, \qquad \forall x \in \R^d,
\end{equation}
then  the extension property for \(\mathcal{K}_{w_1}(F)\)  implies the one for \(\mathcal{K}_{w_2}(F)\).

In Section \ref{section 5}, we obtain various sufficient conditions on a closed set $F \subsetneq \R^d$ in terms of the weight function $w$ for \(\mathcal{K}_w(F)\) to have the extension property. All these conditions express that $F$ should be thick enough at infinity with respect to $w$. Our main result here says that \(\mathcal{K}_w(F)\) has the extension property if, for every \(x\in\partial F\) and every neighborhood \(U\) of \(x\) in $\R^d$, there exists a subset of \(F\) that is \(C^{\infty}\)-diffeomorphic to a parabolic cone, has non-empty intersection with \(U\), is sufficiently large with respect to \(U\), and  does not become too small as \(\lvert x\rvert\to \infty \)\footnote{The local variant of this condition even seems to be new.}, where the exact meaning of large and small depends on $w$. This result contains as special cases weighted versions of both Tidten's original cone condition and a sufficient condition due to Frerick \cite[Theorem 3.15]{Frerick}.  For $\mathcal{S}(\R^d)$, our result gives many natural examples of sets whose corresponding jet space have the extension property but to which the  result of Vladimirov et al.\ quoted above is not applicable.

We also present in this section a necessary condition on $F$ for $\mathcal{K}_w(F)$ to have the extension property in the same spirit as \cite[Proposition 4.12]{Frerick}. It expresses that for every \(x\in F\), every neighborhood \(U\) of \(x\) in $\R^d$, and  every affine hyperplane $H$ containing $x$,  there exists a point in $U \cap F$ that lies sufficiently far from $H$ with respect to $w$ and \(U\).  In particular, it gives examples of sets such that $\mathcal{E}(F)$ has the extension property but $\mathcal{K}_w(F)$ does not.

The final section, Section \ref{sect-examples}, is devoted to two classes of examples. Inspired by Tidten's result on sets of the form \eqref{exampleTidten}, we first study sets of the form  
  \[
    F_{\phi} = \{(x,x_{d+1})\in \R^{d+1}\mid 0\leq x_{d+1}\leq \phi(x)\},
    \]
where $\phi: \R^d \to [0,\infty)$ is continuous. Under mild regularity assumptions on $\phi$, we obtain a complete characterization of the extension property for $\mathcal{K}_w(F_\phi)$ in terms of the behavior of $\phi(x)$ as $|x| \to \infty$. As a concrete example, consider the set
$$
F_{a,b} = \{(x,x_{d+1})\in \R^{d+1}\mid 0\leq x_{d+1}\leq e^{-|x|^a}(1+|x|)^{-b}\},
$$
for $a,b \geq 0$. Then, $\mathcal{B}(F_{a,b})$ has the extension property if and only if $a =b =0$,  $\mathcal{S}(F_{a,b})$ has it if and only if $a =0$, and $\mathcal{H}(F_{a,b})$ always has it if and only if $a \leq 1$. We can also treat more singular sets such as
\begin{equation}
\label{vbintro}
\{(x,x_{d+1})\in \R^{d+1}\mid 0\leq x_{d+1}\leq e^{-|x|^a}(1+|x|)^{-b}(1-\cos(|x|))^\alpha\},
\end{equation}
for fixed $\alpha \in (0,1]$ and $a,b \geq 0$; the conditions on $a$ and $b$ remain the same as above.

The second class of sets we consider are  disjoint unions of cubes, which is inspired by the research in the classical setting on the extension property for closed sets of the form $ \{0\} \cup  \cdots \cup [a_2, b_2] \cup [a_1, b_1]$ with $b_1 > a_1 > b_2 >  \cdots \to 0^+$, see e.g. \cite{Frerick, Goncharov}. Again, under a mild separation condition, we give a full geometric characterization of the extension property for these sets.  This allows us to construct, for any pair of weight functions $w_1$ and $w_2$ for which \eqref{condwe} does not hold, a closed set $F \subsetneq \R^d$ such that $\mathcal{K}_{w_1}(F)$ has the extension property but  $\mathcal{K}_{w_2}(F)$ does not. Condition \eqref{condwe} in the structural result (ii) is therefore necessary, and the extension property for  $\mathcal{K}_{w}(F)$ genuinely depends on the interplay between $w$ and $F$.

\textbf{AI declaration}: During the preparation of this work, generative AI has only been used for language editing. The mathematical results are completely due to the authors.

\section{Preliminaries}
In  this preliminary section, we recall the definition and basic properties of classical  Whitney jets, and provide  the necessary background on the abstract Mittag-Leffler lemma and on linear topological invariants for Fr\'echet spaces.

Throughout this work, $C$ and $c$ denote  positive constants that may change from line to line; what they depend on will always be clear from the context.

\subsection{ Whitney jets}
Let \(F\subsetneq \mathbb{R}^d\) be closed and let $m \in \mathbb{N} \cup \{ \infty \}$. With an \emph{\(m\)-jet} on \(F\), we mean a sequence \(f=(f^{(\alpha)})_{|\alpha|< m+1}\) of continuous real-valued functions on \(F\). For $n \in \mathbb{N}$ with $n < m +1$, we define the \emph{formal Taylor polynomial of order $n$} of $f$ at $y \in F$ as
\[
T^n_y(f)(x) := \sum_{\lvert \alpha \rvert \leq n}\frac{f^{(\alpha)}(y)}{\alpha!} (x-y)^{\alpha}, \qquad x \in \mathbb{R}^d. 
\]
We define the \emph{formal Taylor remainder of order $n$} of $f$ at $y \in F$ as the $n$-jet $R^n_y(f) = (R^n_y(f)^{(\alpha)})_{|\alpha| \leq n}$ on $F$, with
$$
R^n_y(f)^{(\alpha)} := f^{(\alpha)} - \partial^\alpha T^n_y(f)_{\mid F}.
$$   
For all \(y,y'\in F\), $x \in \R^d$, and \(\alpha\in\mathbb{N}^d\) with \(\lvert \alpha\rvert\leq n\),
    \begin{equation}
    \label{silly formula in text}
    \partial^\alpha T_y^n(f)(x) -   \partial^\alpha T_{y'}^n(f)(x) = \sum_{\lvert \beta\rvert\leq n-\lvert \alpha\rvert} \frac{R_{y'}^{n}(f)^{(\alpha+\beta)}(y)}{\beta!}(x-y)^{\beta},
\end{equation}
as follows by Taylor expanding the polynomial in $x$ on the left-hand side around $y$.

An \(m\)-jet $f$ on \(F\) is called a \emph{Whitney \(m\)-jet} on \(F\) if, for all compact \(K\subseteq F\) and \(n\in\mathbb{N},\alpha\in\mathbb{N}^d\) with \(\lvert\alpha\rvert\leq n<m+1\),
    \[
 R^n_y(f)^{(\alpha)}(x)=o(\lvert x-y\rvert^{n-\lvert \alpha\rvert}), \qquad \mbox{if }  \lvert x-y\rvert\to 0,  x,y\in K.
    \]
    We write \(\mathcal{E}^m(F)\) for the space of all Whitney \(m\)-jets on \(F\) and set $\mathcal{E}(F) = \mathcal{E}^\infty(F)$. For  \(K\subseteq F\) compact and $n \in \N$ with \(n<m+1\), we define the seminorms
        \[
        \|f\|_{K,n} := \sup_{x\in K,\lvert \alpha\rvert\leq n}\lvert f^{(\alpha)}(x)\rvert,\quad  
        |f|_{K,n}:=\sup_{\substack{x,y\in K, x\not=y, \\ \lvert \alpha \rvert \leq n}} \frac{\lvert  R^n_y(f)^{(\alpha)}(x) \rvert}{\lvert x-y\rvert^{n-\lvert\alpha\rvert}}, \qquad f \in \mathcal{E}^m(F).
    \]
    We endow \(\mathcal{E}^m(F)\) with the Fr\'echet space topology generated by the family of seminorms  \(\{\|\cdot\|_{K,n}, |\cdot|_{K,n}\mid K\subseteq F \text{ compact},  n<m+1\}\). 

Taylor's theorem implies that the restriction map
$$
 r: C^m(\R^d) \to \mathcal{E}^m(F), \, f \mapsto (\partial^\alpha f_{\mid F})_{|\alpha| < m+1}
$$
is well-defined and continuous. The Whitney extension theorem \cite{Whitney}  asserts that this map is also surjective.

\begin{theorem}\label{Whitney extension theorem}
    Let \(F\subsetneq\mathbb{R}^d\) be closed and let \(m\in\mathbb{N}\cup\{\infty\}\). The restriction map $r: C^m(\R^d) \to \mathcal{E}^m(F)$ is surjective. If $m \in \N$, this map admits a continuous linear right inverse.
    \end{theorem}

\subsection{(Modified) Whitney coverings} 

By a \emph{cube}, we mean  a closed cube in $\R^d$ with  sides parallel to the coordinate axes. Given a cube $Q \subseteq \R^d$, we write $\ell(Q)$ for its side length and  \(c(Q)\) for its center. We denote by $Q^*$ the cube with  the same center as \(Q\) and $\ell(Q^*) = 9\ell(Q)/8$.

  Let $F \subsetneq \R^d$ be closed. A countable family \(\mathcal{Q} = \{ Q_j \}_{j \in \N }\) of  cubes is called a \emph{Whitney covering of $\R^d \backslash F$} if the following conditions are satisfied:
   \begin{itemize}
    \item[$(W1)$]\(\displaystyle \bigcup_{j \in \N} Q_j = \R \backslash F \) and the elements of $\mathcal{Q}$ have mutually disjoint interiors.
             \item[$(W2)$] $\#\{j \in \N \mid x\in Q^*_j\} \leq 12^d$ for all $x \in \R^d$.
        \item[$(W3)$]  \(\operatorname{diam}Q_j \leq d(Q_j,F) \leq 4\operatorname{diam}Q_j\) for all $j \in \N$,
\end{itemize}
where $d(Q_j,F) = \inf_{x \in Q_j, y \in F} |x-y|$ denotes the distance between the sets $Q_j$ and $F$.
It is well-known that such a covering exists, see e.g.\ \cite[Chapter VI, Section 1.1]{Stein}. 

Let  $\mathcal{Q} =\{ Q_j\}_{j \in \N}$ be a Whitney covering of $\R^d \backslash F$ such that for all $j \in \N$ there is $n \in \Z$ with $\ell(Q_j) = 2^n$ (this is always possible, again see \cite[Chapter VI, Section 1.1]{Stein}). Split up all cubes in  $\mathcal{Q}$ with side length greater than one into cubes with side length equal one.

The obtained family of cubes is called a \emph{modified Whitney covering}. Coverings of this type were considered by Vogt \cite[p.~13]{Vogt1983}. 

Let $\mathcal{Q} = \{ Q_j\}_{j \in \N }$ be a (modified) Whitney covering of $\R^d \backslash F$. Proceeding as in \cite[Chapter VI, Section 1.2]{Stein}, one can construct a  partition of the unity $(\varphi_j)_{j \in \N}$ of $\R^d \backslash F$ with $\varphi_j \in C^\infty(\R^d)$ and  $\operatorname{supp} \varphi_j \subseteq Q^*_j$ for all $j \in \N$ such that, for all $\alpha \in \N^d$, there is $C >0$ with
\begin{equation}
\label{pou-cond}
\lvert \partial^\alpha \varphi_j(x)\rvert \leq \frac{C}{(\operatorname{diam}Q_j)^{\lvert \alpha\rvert}}, \qquad \forall j \in \N, x \in \R^d \backslash F.
\end{equation}
    \subsection{The abstract Mittag-Leffler lemma} \label{sect-ML}

A \emph{projective spectrum} \(\mathcal{X}=(X_n,\rho_m^n)\) is a sequence of vector spaces  \((X_n)_{n\in\mathbb{N}}\) together with a family of linear maps \(\rho_m^n\colon X_m\rightarrow X_n\), \(n\leq m\), such that \(\rho_n^n=\operatorname{id}_{X_n}\) and \(\rho_k^n=\rho_m^n\circ \rho_k^m\) for all \(n\leq m\leq k\). We call \(\rho_m^n\) the \emph{linking maps}. Consider the map 
 \[
 \Psi\colon \prod_{n\in\mathbb{N}}X_n\rightarrow \prod_{n\in\mathbb{N}}X_n, (x_n)_{n\in\mathbb{N}}\mapsto (x_n-\rho_{n+1}^n(x_{n+1}))_{n\in\mathbb{N}}.
 \]
 We define the \emph{projective limit} of \(\mathcal{X}\) as the kernel of $\Psi$, that is,
    \[
    \operatorname{Proj } \mathcal{X} = \left\{(x_n)_{n\in \mathbb{N}}\in \prod_{n\in \mathbb{N}} X_n \mid \rho_m^n(x_m) = x_n, \forall m\geq n\right\} .
    \]
     For $k \in \mathbb{N}$, we set
    \[
    \rho^k \colon \operatorname{Proj} \mathcal{X} \rightarrow X_n, (x_n)_{n\in\mathbb{N}} \mapsto x_k .
    \]
 Furthermore, we define the \emph{first derived projective limit} of \(\mathcal{X}\) as the cokernel of \(\Psi\), that is,
 \[
 \operatorname{Proj}^1 \mathcal{X}= \prod_{n\in\mathbb{N}}X_n/\operatorname{im}\Psi.
 \]
Let \(\mathcal{X}=(X_n,\rho_m^n)\) and \(\mathcal{Y}=(Y_n,\sigma_m^n)\) be two projective spectra. A \emph{morphism} \(f=(f_n)_{n\in\mathbb{N}}: \mathcal{X} \to \mathcal{Y}\) is a sequence of linear maps \(f_n\colon X_n\rightarrow Y_n\) satisfying \(f_n\circ \rho_m^n = \sigma_m^n\circ f_m\) for all \(m \geq n\). The \emph{kernel} of $f$ is defined as the projective spectrum  \(\operatorname{ker}f  = (\operatorname{ker}f_n)_{n\in\mathbb{N}}\) with linking maps \({\rho_m^n}_{\vert \operatorname{ker }X_m}\colon \operatorname{ker } X_m \rightarrow \operatorname{ker }X_n\). Moreover, we define the linear map \[
\operatorname{Proj}f\colon \operatorname{Proj}\mathcal{X}\rightarrow \operatorname{Proj}\mathcal{Y}, (x_n)_{n\in\mathbb{N}}\mapsto (f_n(x_n))_{n\in\mathbb{N}}.
\]

We will use the following  fundamental property of the first derived projective limit.
\begin{proposition}\label{Mittag-Leffler}\cite[Proposition 3.1.8]{wengenroth2003derived}
   Let \(\mathcal{X}=(X_n,\rho_m^n)\) and \(\mathcal{Y}=(Y_n,\sigma_m^n)\) be two projective spectra and suppose that \(f=(f_n)\colon\mathcal{X}\rightarrow \mathcal{Y}\) is a morphism such that $f_n: X_n \to Y_n$ is surjective for each $n \in \N$. If   \(\operatorname{Proj}^1\operatorname{ker}f =\{0\}\), the map \(\operatorname{Proj}f\colon \operatorname{Proj}\mathcal{X}\rightarrow\operatorname{Proj}\mathcal{Y}\) is surjective.
   \end{proposition}
We will need the following sufficient condition for  \(\operatorname{Proj }^1 \mathcal{X} = \{0\}\) for projective spectra \(\mathcal{X}\) consisting of Fr\'echet spaces and continuous linking maps. This result is sometimes called the \emph{abstract Mittag-Leffler lemma}.
\begin{proposition}\cite[Theorem 3.2.8]{wengenroth2003derived} \label{ML2} 
    Let \(\mathcal{X}=(X_n,\rho_m^n)\) be a projective spectrum consisting of Fréchet spaces and continuous linking maps $\rho_m^n$. If 
    \[
    \forall n\in\mathbb{N}\,\exists m\geq n: \rho_m^n(X_m)\subseteq \overline{\rho^n(\operatorname{Proj}\mathcal{X})}^{{X_n}},
    \]
    then \(\operatorname{Proj}^1\mathcal{X}=\{0\}\).
\end{proposition}
\subsection{Linear topological invariants}

 Let \(X\) be a Fréchet space with  a  fundamental non-decreasing sequence of seminorms \ \((\|\cdot\|_n)_{n\in\mathbb{N}}\). We denote the topological dual of \(X\) by \(X^{\prime}\) and set 
    \[
    \|x'\|_n^*=\sup_{x \in X, \|x\|_n\leq 1}\lvert \langle x', x \rangle \rvert, \qquad x' \in X^{\prime}, n \in \N. 
    \]
  We say that \(X\) satisfies \((\Omega)\) \cite[p.\ 367]{Meise-Vogt} if 
     \begin{equation}\label{Omega dual}
\begin{gathered}
\forall n\in\mathbb{N}\ \exists m\geq n\ \forall k\geq m\ \exists C>0, \theta\in(0,1): \\
\|x'\|_m^*
\leq C\bigl(\|x'\|_n^*\bigr)^{1-\theta}
       \bigl(\|x'\|_k^*\bigr)^\theta,
\qquad \forall x'\in X'.
\end{gathered}
\end{equation}

\begin{remark}\label{remarkOm}
Let \((U_n)_{n\in\mathbb{N}}\) be a fundamental non-increasing sequence of neighborhoods of the origin in $X$.   By \cite[Lemma 29.13]{Meise-Vogt}, \(X\) has \((\Omega)\) if and only if 
    \[
        \forall n\in\mathbb{N}\,\exists m\geq n\, \forall k\geq m\, \forall \varepsilon>0 \,\exists C,s>0:
         U_m \subseteq \varepsilon U_n + \frac{C}{\varepsilon^s}U_k.
    \]  
\end{remark}

The Fr\'echet space \(X\)  is said to satisfy \((DN)\) \cite[p.\ 359]{Meise-Vogt} if 
    \begin{equation}\label{(DN) with delta}
    \begin{gathered}
   \exists n\in\mathbb{N}, \delta \in (0,1) \,\forall m\geq n\,\exists k\geq m, C>0: \\
    \|x\|_m \leq C\|x\|_k^{\delta}\|x\|_n^{1-\delta}, \qquad \forall x\in X.
    \end{gathered}
    \end{equation}
 Next, we introduce K\"othe sequence spaces of type \(\lambda^{\infty}(A)\) \cite[Chapter 27]{Meise-Vogt}. A matrix \(A=(a_{i,j})_{i,j\in\mathbb{N}}\) of positive numbers is called a \emph{K\"othe matrix} if \(a_{i,j}\leq a_{i,j+1}\) for all \(i,j\in\mathbb{N}\).  We associate to \(A\) the \emph{K\"othe sequence space}
     \[
     \lambda^{\infty}(A):=\{x=(x_i)_{\in\mathbb{N}} \in \R^\N \mid \|x\|_j = \sup_{i\in\mathbb{N}} a_{i,j}\lvert x_i\rvert<\infty, \forall j\in \mathbb{N}\},
     \]
     which we endow with the Fréchet space topology generated by the family of norms \(\{\|\cdot\|_j \mid  j\in\mathbb{N}\}\).

We will use the following version of the $(DN)$-$(\Omega)$  splitting theorem of Vogt and Wagner.
\begin{proposition}\cite[Theorems 1.8, 3.8 (ii), and 5.1]{Vogt Ext^1}\label{Vogt-Wagner}
Let \(T\colon X\rightarrow Y\) be a surjective continuous linear map  between two Fréchet spaces \(X\) and \(Y\). Assume that
\begin{itemize}
    \item[\((i)\)]  \(\operatorname{ker}T\) is isomorphic to a K\"othe sequence space \(\lambda^{\infty}(A)\) that has \((\Omega)\).
    \item[\((ii)\)] \(Y\) has \((DN)\).
    \end{itemize}
Then, \(T: X \to Y\) admits a continuous linear right inverse.
\end{proposition}
In view of Proposition \ref{Vogt-Wagner}, it is crucial to be able to decide when a K\"othe sequence space \(\lambda^{\infty}(A)\) has \((\Omega)\). Below, we characterize \((\Omega)\) for \(\lambda^{\infty}(A)\) in terms of the matrix \(A\); this result is certainly known, but as we could not find an exact reference, we include the proof for the reader's convenience.

\begin{theorem}\label{omega sequence space}
Let \(A=(a_{i,j})_{i,j\in\mathbb{N}}\) be a K\"othe matrix. The space \(\lambda^{\infty}(A)\) has \((\Omega)\) if and only if 
\begin{equation}\label{omega condition on matrix}
\begin{gathered}
\forall n\in\mathbb{N}\,\exists m\geq n\,\forall k\geq m\,\exists C>0\,\exists \theta \in(0,1): \\a_{i,m}^{-1}\leq C a_{i,n}^{-(1-\theta)}a_{i,k}^{-\theta},\qquad \forall i\in\mathbb{N}.
\end{gathered}
\end{equation}
\end{theorem}
\begin{proof}
\(\Longleftarrow\): By Remark \ref{remarkOm}, it suffices to show that 
$$
  \begin{gathered}
        \forall n\in\mathbb{N}\,\exists m\geq n\, \forall k\geq m \,\exists C,s>0 \, \forall x \in \lambda^\infty(A), \|x \|_m \leq 1 \\
        \forall \varepsilon > 0 \, \exists y \in  \lambda^\infty(A): \, \|x-y\|_n\leq \varepsilon \text{ and }\|y\|_k \leq C\varepsilon^{-s}. 
        \end{gathered}
$$
Let  \(n\in\mathbb{N}\) be arbitrary. Pick \(m\geq n\) as in \eqref{omega condition on matrix}. Let $k \geq m$ be arbitrary. Pick \(C>0\) and \(\theta \in (0,1)\)  as in \eqref{omega condition on matrix}. Let $x \in \lambda^\infty(A)$ with $\|x\|_m \leq 1$ and $\varepsilon >0$ be arbitrary.  Define \(I = \{i\in\mathbb{N} \mid a_{i,n}\leq \varepsilon a_{i,m}\}\) and $s = 1/ \theta$.
Condition \eqref{omega condition on matrix} implies that \(a_{i,k}<C^{s}\varepsilon^{-s}a_{i,m}\) for all \(i\in\mathbb{N}\setminus I\). Define \(y=(y_i)_{i\in\mathbb{N}}\in\lambda^{\infty}(A)\) as

 \[
  y_i=\begin{cases}
      0 \text{ if } i\in I, \\
      x_i \text{ if } i\in\mathbb{N}\setminus I.
  \end{cases}
  \]
 Then,  \begin{align*}
\|x-y\|_n = \sup_{i\in I}a_{i,n} \lvert x_i\rvert \leq \varepsilon \qquad \mbox{and} \qquad \|y\|_k =\sup_{i\in\mathbb{N}\setminus I}a_{i,k} \lvert x_i\rvert \leq C^{s}\varepsilon^{-s}.
  \end{align*}
  \(\Longrightarrow:\) Given \(i\in\mathbb{N}\), we define the evaluation functional \(\delta_i\in (\lambda^{\infty}(A))^{\prime}\) by \(\langle \delta_i, x \rangle =x_i\) for  \(x=(x_j)_{j\in\mathbb{N}}\in \lambda^{\infty}(A)\). Note that \(\|\delta_i\|_n^*=a_{i,n}^{-1}\) for all \(n\in\mathbb{N}\).
The result now follows by setting \(x'=\delta_i\), $i \in \N$, in \eqref{Omega dual}. \end{proof}
We will use the following consequence of Theorem \ref{omega sequence space}.
\begin{corollary}\label{omega sequence space example}
Let  \((a_i)_{i\in\mathbb{N}}\) be a sequence of positive numbers with $a_i \geq 1$ for all $i \in \N$. Set  \(A=(a_i^j)_{i,j\in\mathbb{N}}\). Then, \(\lambda^{\infty}(A)\)  has \((\Omega)\). 
\end{corollary}

\section{Weighted spaces of smooth functions and Whitney jets}
In this section, we define and discuss the weighted spaces of smooth functions and Whitney jets that we will work with throughout this paper.
We begin by introducing weight functions.
\begin{definition}
   A function \(w\colon \mathbb{R}^d\rightarrow [0,\infty)\) is called a \emph{weight function} if there are $A,D > 1$ such that   
    $$
    \sup_{\lvert y\rvert\leq 1}w(x+y)\leq Aw(x)+\log D, \qquad \forall x\in\mathbb{R}^d.
   $$
\end{definition}

From now on, $w$ always stands for a weight function.

\begin{remark}
By an iteration argument, one can show that, for every $r >0$, there are $A_r, D_r > 1$ such that
$$
    \sup_{\lvert y\rvert\leq r}w(x+y)\leq A_rw(x)+\log D_r, \qquad \forall x\in\mathbb{R}^d.
$$
In what follows, \(A_r\) denotes a constant for which the above estimate holds.
\end{remark}
    We are ready to introduce the weighted spaces  of smooth functions and Whitney jets we shall be concerned with in this article. 
    \begin{definition} Let \(m\in\mathbb{N}\cup\{\infty\}\). We define \(\mathcal{K}_w^m(\mathbb{R}^d)\) as the space consisting of all  \(f\in C^m(\mathbb{R}^d)\) such that, for  all $N \geq 0$ and  \(n\in\mathbb{N}\)  with \(n<m+1\),
    \[
\vertiii{f}_{N,n} := \sup_{x\in\mathbb{R}^d,\lvert \alpha\rvert \leq n} e^{Nw(x)}\lvert \partial^\alpha f(x)\rvert <\infty.
    \]
 We endow  \(\mathcal{K}_w^m(\mathbb{R}^d)\) with the Fr\'echet space topology generated by the family of norms \(\{\vertiii{\cdot}_{N,n}\mid N\geq 0,n<m+1\}\).  We write $\mathcal{K}_w(\R^d) = \mathcal{K}_w^{\infty}(\R^d)$.

    \end{definition}
  We now introduce weighted spaces of Whitney jets, which are the main objects of study in this article. Their definition is motivated by the growth conditions that Taylor's theorem imposes on the Taylor remainder  of elements of \(\mathcal{K}_w^{m}(\mathbb{R}^d)\).
 
        \begin{definition}
        Let \(F\subsetneq\mathbb{R}^d\) be closed and let \(m\in\mathbb{N}\cup\{\infty\}\). We define \(\mathcal{K}^m_w(F)\) as the space consisting of all  $f \in \mathcal{E}^m(F)\) such that, for all $N \geq 0$ and \(n\in\mathbb{N}\) with \(n<m+1\),
        $$
        \|f\|_{N,n} :=\sup_{x\in F,\lvert \alpha\rvert \leq n}e^{Nw(x)}\lvert f^{(\alpha)}(x)\rvert <\infty
        $$
        and 
        $$
        |f|_{N,n} :=\sup_{\substack{x,y\in F, 0<\lvert x-y\rvert \leq 1 \\ \lvert\alpha\rvert\leq n}} e^{Nw(x)}\frac{\lvert R_y^n(f)^{(\alpha)}(x)\rvert}{\lvert x-y\rvert^{n-\lvert\alpha\rvert}}<\infty.
        $$
         We endow  \(\mathcal{K}_w^m(F)\) with the Fr\'echet space topology generated by the family of seminorms \(\{\| \cdot \|_{N,n}, | \cdot |_{N,n}\mid N \geq 0, n<m+1\}\). We call \(\|\cdot\|_{N,n}\)  \emph{weighted sup-norms} and \(|\cdot|_{N,n}\)  \emph{weighted Whitney seminorms}. We write $\mathcal{K}_w(F) = \mathcal{K}_w^{\infty}(F)$.
    
          \end{definition}
    \begin{lemma}\label{alternative topology}
    Let \(F\subsetneq\mathbb{R}^d\) be closed and let \(m\in\mathbb{N}\cup\{\infty\}\).  Let \(\delta\colon F\rightarrow (0,\infty)\) be a bounded  function such that, for some $c,L >0$, 
\begin{equation}
\label{conddeltaf}
\delta(x)\geq ce^{-Lw(x)}, \qquad \forall x\in F. \
\end{equation}
   Define, for \(N \geq 0,n\in\mathbb{N}\) with \(n<m+1\),
        \[
        |f|_{N,n,\delta} := \sup_{\substack{x,y\in F, 0<\lvert x-y\rvert \leq \delta(x) \\ \lvert\alpha\rvert\leq n}} e^{Nw(x)}\frac{\lvert  R_y^n(f)^{(\alpha)}(x) \rvert}{\lvert x-y\rvert^{n-\lvert\alpha\rvert}}, \qquad f \in\mathcal{E}^m(F).
        \]
        Then,  $f \in\mathcal{E}^m(F)$ belongs to \(\mathcal{K}_w^m(F)\) if and only if \(\|f\|_{N,n}<\infty\) and \(|f|_{N,n,\delta}<\infty\) for all  \(N \geq 0,n\in\mathbb{N}\) with \(n<m+1\).
        Moreover, the topology of \(\mathcal{K}_w^m(F)\) is generated by the family of seminorms \(\{\|\cdot\|_{N,n},|\cdot|_{N,n,\delta}\mid N\geq 0,n<m+1\}\).
    \end{lemma}
    \begin{proof}
        Clear.
    \end{proof}
    \begin{example}\label{example weighted spaces}  
    (i)  Let \(w(x)=0\). Then,  \(\mathcal{K}_{w}(\mathbb{R}^d)=\mathcal{B}(\mathbb{R}^d)\) is the space of smooth functions which, together will all their partial derivatives, are bounded on $\R^d$. \\
    (ii) Let \(w(x)=\log(1+\lvert x\rvert)\). Then,  \(\mathcal{K}_{w}(\mathbb{R}^d)=\mathcal{S}(\mathbb{R}^d)\) is the Schwartz space of rapidly decreasing smooth functions. \\
    (iii) Let $w_p(x) = |x|^p$, $p >0$. We write $\mathcal{K}_{p}(\R^d) = \mathcal{K}_{w_p}(\R^d)$. For $p = 1$, we get the  Hasumi-Silva space $\mathcal{K}_{1}(\R^d) = \mathcal{H}(\R^d)$ of superexponentially decreasing smooth functions \cite{Hasumi}. The spaces $\mathcal{K}_{p}(\R^d)$ with $p >1$ are considered in  \cite{S-Z}. \\
Given \(F\subsetneq \mathbb{R}^d\) closed, we write \(\mathcal{B}(F)\), \(\mathcal{S}(F)\), \(\mathcal{H}(F)\), and \(\mathcal{K}_p(F)\) with the obvious meaning.
    \end{example}
    Finally, we discuss when the weighted sup-norms solely induce the topology on \(\mathcal{K}_w(F)\).
    Given \(F\subsetneq \mathbb{R}^d\) and \(x,y\in F\), we define \(d_F(x,y)\) as the infimum of the lengths of all rectifiable curves that lie entirely in \(F\) and connect \(x\) and \(y\). If there is no such rectifiable curve, we set \(d_F(x,y)=\infty\).
    
    It follows from \cite[Corollary 2.14]{Bierstone survey} that the topology on \(\mathcal{E}(F)\) is generated by the family of norms \(\{\|\cdot\|_{K,n}\mid K\subseteq F \text{ compact},n\in\mathbb{N}\}\) if, for every \(x\in F\), there are \(\delta,\gamma,C>0\) such that \begin{equation}\label{classical distance cond}
    d_{F\cap \overline{B}(x,\delta)}(x,y)\leq C\lvert x-y\rvert^{\gamma},\quad \forall y\in F\cap \overline{B}(x,\delta).
    \end{equation}
    The next theorem can be seen as a weighted version of the previous result; it uses some ideas from  \cite[Theorems 2.3.10 and 2.3.11]{HormanderI}.
    \begin{theorem}\label{lemma no Whitney norms}
    Let \(F\subsetneq\mathbb{R}^d\) be closed. Suppose that there are a bounded function \(\delta\colon F\rightarrow (0,\infty)\) satisfying \eqref{conddeltaf} for some $c,L >0$, and $\tau,C,Q >0$ such that 
    \begin{equation}\label{condition on distance}
d_{F\cap \overline{B}(x,\tau)}(x,y) \leq Ce^{Qw(x)}\lvert x-y\rvert^{\gamma}, \qquad \forall x,y\in F \text{ with } |x-y| \leq \delta(x).
    \end{equation}
    Then, \(\mathcal{K}_w(F)=\{f\in \mathcal{E}(F)\mid \|f\|_{N,n}<\infty, \forall N \geq 0,n\in\mathbb{N}\}\) and the topology of \(\mathcal{K}_w(F)\) is generated by the family of norms \(\{\|\cdot\|_{N,n}\mid N \geq 0,n\in\mathbb{N}\}\).
\end{theorem}
\begin{proof}
Define  \(\widetilde{\mathcal{K}}_w(F)=\{f\in \mathcal{E}(F)\mid \|f\|_{N,n}<\infty,  \forall N,n\in\mathbb{N}\}\) and endow this space with the locally convex topology generated by the family of norms $\{ \| \cdot \|_{N,n} \mid N,n \in \N\}$. We need to show that   \(\widetilde{\mathcal{K}}_w(F) =  {\mathcal{K}}_w(F) \) as locally convex spaces. By definition, \({\mathcal{K}}_w(F)   \subseteq \widetilde{\mathcal{K}}_w(F) \) continuously. We now show that  \(\widetilde{\mathcal{K}}_w(F)  \subseteq {\mathcal{K}}_w(F) \) continuously.
 By Lemma \ref{alternative topology}, it suffices to show that, for all \(N\geq 0,n\in\mathbb{N}\), there are \(M\geq 0,m\in\mathbb{N}\), and \(C>0\) such that
    \begin{equation}\label{No Whitney norms}
        |f|_{N,n,\delta}\leq C\|f\|_{M,m}, \quad \forall f \in \widetilde{\mathcal{K}}_w(F).
    \end{equation}
Let $N\geq 0,n\in \N$.  Let \(x,y\in F\) with \(\lvert x-y\rvert \leq \delta(x)\) be arbitrary.
Take any rectifiable curve that connects \(x\) and \(y\) and lies entirely in \(F\cap \overline{B}(x,\tau)\). Let \(x(s)\), \(s\in [0,s_0]\), be a parametrization of this curve with arc length as parameter and \(x(0)=y\) and \(x(s_0)=x\). For $f \in \widetilde{\mathcal{K}}_w(F)$ , $m \in \N$, and \(\alpha\in\mathbb{N}^d\) with \(\lvert\alpha\rvert\leq m\), we define
    \[
    F_{\alpha}(s) = R^m_y(f)^{(\alpha)}(x(s)), \qquad s \in [0,s_0].
       \]
    We first show that, for all \(m\in\mathbb{N}\) and for all \(\alpha\in\mathbb{N}^d\) with \(\lvert  \alpha\rvert\leq m\), there is \(C>0\) such that, for all $f \in \widetilde{\mathcal{K}}_w(F)$,
    \begin{equation}\label{inductive inequality}
    e^{Nw(x)}\lvert F_{\alpha}(s)\rvert \leq Cs^{m-\lvert\alpha\rvert} \sup_{\substack{z\in F,\lvert z-x\rvert \leq \tau \\ \lvert \beta\rvert\leq m}}e^{A_\tau N w(z)}\lvert f^{(\beta)}(z)\rvert, \qquad \forall s \in [0,s_0].
    \end{equation}
We prove this by induction on $|\alpha|$, starting with \(\lvert \alpha\rvert = m\).  In this case, there is $C >0$ such that
    \begin{align*}
    e^{Nw(x)}\lvert F_{\alpha}(s)\rvert 
    &\leq C \left (e^{A_\tau Nw(x(s))}\lvert f^{(\alpha)}(x(s))\rvert + e^{A_\tau N w(y)}\lvert f^{(\alpha)}(y)\rvert \right) \\
    &\leq C\sup_{\substack{z\in F,\lvert z-x\rvert \leq \tau \\ \lvert \beta\rvert\leq m}}e^{A_\tau Nw(z)}\lvert f^{(\beta)}(z)\rvert.
    \end{align*}
    Next, take \(\lvert \alpha\rvert <m\) and assume that \eqref{inductive inequality} holds for all multi-indices of length $|\alpha|+1$. Note that the curve \(s\mapsto x(s)\) is Lipschitz continuous of order 1 and thus absolutely continuous on $[0,s_0]$. Hence, it is  almost everywhere differentiable on \([0,s_0]\). By using Theorem \ref{Whitney extension theorem}, we find that 
   \(F_{\alpha}^{\prime}(s) 
        = \sum_{j=1}^d x_j^{\prime}(s) F_{\alpha+e_j}(s)\) for almost all $s \in [0,s_0]$.
    Since we took arc length as parameter, we get that \(\lvert x^{\prime}(s)\rvert =1\) for almost all $s \in [0,s_0]$.
   Using the induction hypothesis and \(F_{\alpha}(0)=0\), we find that there is $C >0$ such that
    \begin{align*}
        e^{Nw(x)}\lvert F_{\alpha}(s)\rvert &\leq e^{Nw(x)}\int_{0}^s\lvert F_{\alpha}^{\prime}(t)\rvert \mathrm{d}t 
        \leq e^{Nw(x)}\sum_{j=1}^d \int_0^s \lvert F_{\alpha+e_j}(t)\rvert \mathrm{d}t\\
       & \leq Cs^{m-\lvert\alpha\rvert} \sup_{\substack{z\in F,\lvert z-x\rvert \leq \tau \\ \lvert \beta\rvert\leq m}}e^{A_\tau N w(z)}\lvert f^{(\beta)}(z)\rvert.
          \end{align*}
Set $ m = \lceil n/\gamma \rceil $ and $M = A_{\tau}(N+mQ)$. Putting \(s=s_0\) in \eqref{inductive inequality}, taking the infimum over all rectifiable curves in \(F\cap\overline{B}(x,\tau)\) that connect \(x\) and \(y\), and applying \eqref{condition on distance} implies that there is $C >0$ such that, for all $f \in \widetilde{\mathcal{K}}_w(F)$ and $\alpha \in \N^d$ with $|\alpha| \leq m$,
    \begin{align*}
        e^{Nw(x)}\lvert R_{y}^{m}(f)^{(\alpha)}(x)\rvert &\leq C\left(e^{Qw(x)}\lvert x-y\rvert^{\gamma}\right)^{m-\lvert\alpha\rvert}\sup_{\substack{z\in F,\lvert z-x\rvert \leq \tau \\ \lvert \beta\rvert\leq m}}e^{A_\tau N w(z)}\lvert f^{(\beta)}(z)\rvert \\
        &\leq C \lvert x-y\rvert^{n-\lvert \alpha\rvert}\|f\|_{M,m}.
    \end{align*}  
We  obtain that, for all $\alpha \in \N^d$ with $|\alpha| \leq n$,
    \begin{align*}
       e^{Nw(x)}\lvert R_y^n(f)^{(\alpha)}(x)\rvert &\leq   e^{Nw(x)}\lvert R_y^m(f)^{(\alpha)}(x)\rvert
       + e^{Nw(x)}\left\lvert\sum_{n-\lvert \alpha\rvert<\lvert\beta\rvert\leq m-\lvert\alpha\rvert}f^{(\alpha+\beta)}(y)\frac{(x-y)^\beta}{\beta!}\right\rvert \\
       &\leq C\lvert x-y\rvert^{n-\lvert\alpha\rvert}\|f\|_{M,m},
    \end{align*}   
    which implies \eqref{No Whitney norms}.
\end{proof}
\begin{remark}
Let \(F\subsetneq \mathbb{R}^d\) be closed and let \(m\in\mathbb{N}\). If \eqref{condition on distance} holds for \(\gamma=1\), then \(\mathcal{K}_w^m(F)=\{f\in\mathcal{E}^m(F)\mid \|f\|_{n,m}<\infty,  \forall N\geq 0\}\) and the topology on \(\mathcal{K}_w^m(F)\) is generated by the family of norms \(\{\|\cdot\|_{N,m}\mid N\geq 0\}\). This follows by the same argument as in the proof of Theorem \ref{lemma no Whitney norms}. Compare this result with the following theorem from \cite[Proposition 2.13]{Bierstone survey}: The topology on \(\mathcal{E}^m(F)\) is generated by the family of norms \(\{\|\cdot\|_{K,m}\mid K\subseteq F \text{ compact}\) if, for every $x \in F$, there are $\delta,C >0$ such that \eqref{condition on distance} holds with \(\gamma =1\).
\end{remark}

To illustrate Theorem \ref{lemma no Whitney norms},  we now discuss a class of closed sets $F \subsetneq \R^{d+1}$ for which  the family of sup-norms induces the topology on \(\mathcal{K}_w(F)\). We need the following definition.

\begin{definition}\label{defphi}
Given a continuous function \(\phi\colon \mathbb{R}^d\rightarrow [0,\infty)\), we  define the following closed set in $\R^{d+1}$
    \[
    F_{\phi} := \{(x,x_{d+1})\in \R^{d+1}\mid 0\leq x_{d+1}\leq \phi(x)\}.
    \]
\end{definition}

\begin{example}\label{cuspidalnot}
Let \(\phi\colon \mathbb{R}^d\rightarrow [0,\infty)\). Assume that there are $C,R >0$ and $\alpha \in (0,1]$ such that        
 \begin{equation}\label{Lip^alpha bound}
   \lvert \phi(x)-\phi(y)\rvert \leq  Ce^{Rw(x,\phi(x))}\lvert x-y\rvert^{\alpha}, \qquad \forall x,y\in \R^d.
    \end{equation}
This condition means that $\phi$ is $\operatorname{Lip}^\alpha$ at every point $x \in \R^d$ with a Lipschitz bound whose growth is controlled with respect to $w$ as $|x| \to \infty$. Hence, the set $F_\phi$ does not become too cuspidal in the direction of the $x_{d+1}$-axis as $|x| \to \infty$.

We now use Theorem \ref{lemma no Whitney norms} to show that \(\mathcal{K}_w(F_\phi)=\{f\in\mathcal{E}(F_{\phi})\mid \|f\|_{N,n}<\infty,  \forall N\geq 0,n\in\mathbb{N}\}\) and that the topology on \(\mathcal{K}_w(F_{\phi})\) is generated by the family of norms \(\{\|\cdot\|_{N,n}\mid N \geq 0,n\in\mathbb{N}\}\).
Pick an arbitrary \(\tilde{x}=(x,x_{d+1})\in F_{\phi}\) and set \(\delta(\tilde{x})=e^{-\frac{A_1R}{\alpha}w(\tilde{x})}\).
Let \(\tilde{y}=(y,y_{d+1})\in F_{\phi}\cap\overline{B}(\tilde{x},\delta(\tilde{x}))\) be arbitrary.
If there is no \(t\in \mathbb{R}^d\) with \((t,\phi(t))\in \overline{B}(\tilde{x},\delta(\tilde{x}))\), the line segment \([\tilde{x},\tilde{y}]\) is  contained in \(F_{\phi}\cap \overline{B}(\tilde{x},\delta(\tilde{x}))\). Hence, \(d_{F_{\phi}\cap \overline{B}(\tilde{x},\tau)}(\tilde{x},\tilde{y})= \lvert \tilde{x}-\tilde{y}\rvert\) for any \(\tau \geq 1\). Next, assume that there is \(t\in\mathbb{R}^d\) with \((t,\phi(t))\in \overline{B}(\tilde{x},\delta(\tilde{x}))\). Condition \eqref{Lip^alpha bound} implies that there is \(D\geq1\) such that  \(\lvert (z,\phi(z))-\tilde{x}\rvert \leq D\) for all \(z\in\mathbb{R}^d\) with \(\lvert z-x\rvert \leq \delta(\tilde{x})\). Set \(u=\operatorname{argmin}_{z\in [x,y]}\phi(z)\) and assume that \(\phi(u)\leq \min\{x_{d+1},y_{d+1}\}\); the other cases can be handled in a similar way (cf.\ \cite[Proposition 3.8]{Rainer II}).
We define \(\Gamma\) as the polygonal path that consists of the line segments \([\tilde{x},(x,\phi(u))]\), \([(x,\phi(u)),(y,\phi(u))]\), and \([(y,\phi(u)),\tilde{y}]\). The definition of $u$ and  \(\max\{\lvert \tilde{x}-(u,\phi(u))\rvert,\lvert \tilde{x}-\tilde{y}\rvert\}\leq D\) yield that \(\Gamma\subseteq \overline{B}(\tilde{x},D\sqrt{d})\cap F_{\phi}\). Using \eqref{Lip^alpha bound}  once more, we can bound the length of \(\Gamma\) by
\[
\phi(x)-\phi(u)+\lvert x-y\rvert + \phi(y)-\phi(u)  \leq Ce^{Rw(u,\phi(u))}\lvert \tilde{x}-\tilde{y}\rvert^{\alpha}\leq Ce^{A_DRw(\tilde{x})}\lvert \tilde{x}-\tilde{y}\rvert^{\alpha},
\]
which implies, for \(\tau=D\sqrt{d}\), that \(d_{F_{\phi}\cap \overline{B}(\tilde{x},\tau)}(\tilde{x},\tilde{y})\leq Ce^{A_DRw(\tilde{x})}\lvert \tilde{x}-\tilde{y}\rvert^{\alpha}\). 
The result thus follows from Theorem \ref{lemma no Whitney norms}. 
\end{example}
We end this section by giving an example of a closed set \(F\subsetneq\mathbb{R}^d\) such that, for every $x \in F$, there are $\delta,C >0$ such that \eqref{condition on distance} holds with \(\gamma=1\), but for which \(\mathcal{K}_w^{m}(F)\not =\{f\in\mathcal{E}^m(F)\mid \|f\|_{N,n}<\infty, \forall N\geq 0,n<m+1\}\) and for which the topology of \(\mathcal{K}_w^{m}(F)\) is strictly finer than the one generated by the family of norms $\{\|\cdot \|_{N,n} \mid N\geq 0,n<m+1\}\).
\begin{example}
Let \(m\in \mathbb{N}^+\cup\{\infty\}\). For $k \in \N$, we define \[I_k=[k,k+\frac{1}{8}e^{-kw(k,0,...,0)-k}]\times [0,1]^{d-1}, \qquad  J_k=[k+\frac{3}{8}e^{-kw(k,0,...,0)-k},k+\frac{1}{2}]\times [0,1]^{d-1},\] and set \(F=\bigcup_{n\in\mathbb{N}} I_k\cup J_k\).  Since \(F\) is a disjoint union of convex sets, every $x \in F$ satisfies  \eqref{condition on distance} with \(C=\gamma =1\)  and some $\delta >0$. We write $ \widetilde{\mathcal{K}}^m_{w}(F)= \{f\in\mathcal{E}^m(F)\mid \|f\|_{N,n}<\infty, \forall N\geq 0,n < m+1\}\). 

We first show that \(\mathcal{K}^m_{w}(F)\not=\widetilde{\mathcal{K}}^m_{w}(F)\). Define \(f(x)=e^{-kw(k,0,...,0)}\) if \(x\in I_k\) and \(f(x)=0\) if \(x\in J_k\). Note that we may view \(f\) as an element of \(\widetilde{K}^m_{w}(F)\). We claim that \(f\not \in \mathcal{K}^m_{w}(F)\). Indeed, set \(x_k=(k+ \frac{1}{8}e^{-kw(k,0,...,0)-k},0,...,0)\in F\) and \(y_k=(k+\frac{3}{8}e^{-kw{(n,0,...,0)-k}},0,...,0)\in F\) for \(k\in\mathbb{N}\). Then, \(\lvert x_k-y_k\rvert\leq 1\) for all \(k\in\mathbb{N}\). Since 
\[
\lvert f\rvert_{0,1}\geq \frac{\lvert f(x_k)-f(y_k)\rvert}{\lvert x_k-y_k\rvert}= 4e^{k} \to \infty \text{ as } k\to \infty, 
\]
we see that \(f\not \in \mathcal{K}^m_{w}(F)\). 

Next, we prove that the topology of \(\mathcal{K}_w^m(F)\) is strictly finer than the one generated by the family of norms \(\{\|\cdot\|_{N,n}\mid N\geq 0,n<m+1\}\). Assuming this is not the case, we find \(n<m+1\), \(N\geq 0\), and \(C>0\) such that
\[
\lvert f\rvert_{0,1}\leq C \|f\|_{N,n},\quad \forall f\in \mathcal{K}_w^m(F). 
\]
Define, for all \(k\in\mathbb{N}\), \(f_k(x)=e^{-kw(k,0,...,0)}\) if \(x\in I_k\) and \(f_k(x)=0\) for all other \(x\in F\). Clearly, \(f_k\in \mathcal{K}_w(F)\subseteq \mathcal{K}_w^m(F)\) for all \(k\in\mathbb{N}\). Let \(x_k\) and \(y_k\)  be as before. Then, there is \(C>0\) such that
\[
4e^k=\frac{\lvert f_k(x_k)-f_k(y_k)\rvert}{\lvert x_k-y_k\rvert}\leq \lvert f_k\rvert_{0,1}\leq C\|f_k\|_{N,n}\leq Ce^{(A_1N-k)w(k,0,...,0)}, \qquad \forall k\in \mathbb{N},
\]
 a contradiction.
 
\end{example}

\section{A Whitney-type extension theorem for $\mathcal{K}^m_w(F)$}\label{weighted Whitney}

Let \(F\subsetneq \mathbb{R}^d\) be closed and let  \(m\in\mathbb{N}\cup \{\infty\}\). Taylor's theorem implies that the restriction map
$$
r: \mathcal{K}^m_w(\R^d) \to \mathcal{K}^m_w(F), \, f \mapsto (\partial^\alpha f_{\mid F})_{|\alpha| < m+1}
$$
is well-defined and continuous. The goal of this section is to show that this map is also surjective, thereby providing a weighted version of Whitney's extension theorem.

 We start with the case \(m\in\mathbb{N}\), for which Whitney's original construction\cite{Whitney} still works. Given $\delta >0$ and $F \subseteq \R^d$, we set $F_\delta =  F + \overline{B}(0,\delta)$.
 \begin{theorem}\label{weighted Whitney extension theorem}
Let \(F\subsetneq \mathbb{R}^d\) be closed and let  \(m\in\mathbb{N}\).  The restriction map  $r: \mathcal{K}^m_w(\R^d) \to \mathcal{K}^m_w(F)$ admits a continuous linear right inverse. In particular, it is surjective.
\end{theorem}
\begin{proof}
 Let \(\{Q_j\}_{j\in\mathbb{N}}\) be a Whitney covering of \(\mathbb{R}^d\setminus F\). Choose a  partition of the unity $(\varphi_j)_{j \in \N}$ of $\R^d \backslash F$ with $\varphi_j \in C^\infty(\R^d)$ and  $\operatorname{supp} \varphi_j \subseteq Q^*_j$ for all $j \in \N$ that satisfies \eqref{pou-cond}. Property \((W3)\) and  \eqref{pou-cond} imply that, for all $\alpha \in \N^d$, there is $C >0$ such that 
\begin{equation}
\label{inproofboundpou}
\lvert \varphi_j^{(\alpha)}(x)\rvert \leq \frac{C}{d(x,F)^{\lvert \alpha\rvert}},  \qquad \forall j \in \N, x \in \R^d \backslash F,
\end{equation}
where $d(x,F)$ denotes the distance from $x$ to $F$. 
Pick \(\psi\in \mathcal{B}(\mathbb{R}^d)\)  with \(\operatorname{supp}\psi\subseteq F_1\), and \(\psi\equiv 1\) on \(F_{1/2}\). Take, for all \(j\in\mathbb{N}\), some \(y_j\in F\) with \(d(F,Q_j)=d(y_j,Q_j)\). 
For \(f\in\mathcal{E}^m(F)\), we define
\[
E(f)(x) := \begin{cases}
    f^{(0)}(x),  &\text{ if } x\in F,\\
   \displaystyle \psi(x)\sum_{j\in\mathbb{N}}T_{y_j}^m(f)(x)\varphi_j(x), &\text{ if } x\in\mathbb{R}^d\setminus F.
\end{cases}
\] 
Proceeding as in  \cite[Chapter VI, Sections 2.3 and 4.7]{Stein} (see also \cite{Whitney}),  one can show that $E(f) \in C^m(\R^d)$ and  \(\partial^{\alpha} E(f)_{\mid F}=f^{(\alpha)}\) for all \(\alpha\in\mathbb{N}^d\) with \(\lvert \alpha\rvert\leq m\).  Hence, it suffices to show that the map  \( E\colon \mathcal{K}_w^m(F)\rightarrow \mathcal{K}_w^m(\mathbb{R}^d)\) is well-defined and continuous. Note that, for all $N \geq 0$,
$$
\sup_{\substack{x\in F\\  |\alpha| \leq m}} e^{Nw(x)}\lvert \partial^\alpha E(f) \rvert = \|f\|_{N,m}, \qquad \forall f \in  \mathcal{K}_w^m(F).
$$
Since  \(\psi\in \mathcal{B}(\mathbb{R}^d)\)  and \(\operatorname{supp}\psi\subseteq F_1\), Lemma \ref{alternative topology} yields that it is enough to show that there is $B \geq 1$ such that, for all $N \geq 0$, there are $M \geq 0$ and $C >0$ with
$$
\sup_{\substack{x\in F_1\setminus F\\ \lvert \alpha\rvert+\lvert \beta\rvert\leq m}} e^{Nw(x)}\left\lvert \sum_{j\in\mathbb{N}}\partial^{\alpha}T_{y_j}^m(f)(x) \partial^{\beta}\varphi_j(x)\right\rvert \leq C\max\{\|f\|_{M,m},|f|_{M,m,B}\}, \qquad \forall f \in  \mathcal{K}_w^m(F).
$$
For every $x \in F_1$, we select some \(x^*\in F\) with \(\lvert x-x^*\rvert=d(x,F)\leq 1\). Condition $(W3)$ implies that there is \(B\geq 1\) such that \(\lvert x^*-y_j\rvert \leq Bd(x,F)\) for all \(j\in\mathbb{N}\) and \(x\in Q_j^*\).  Let $N \in \N$ and  \(\alpha,\beta\in \mathbb{N}^d\) with \(\lvert \alpha\rvert +\lvert \beta\rvert \leq m\) be arbitrary. Assume first that \(\beta \not =0\). Then, we  get that \(\sum_{j\in\mathbb{N}} (\partial^{\beta}\varphi_j)(x)=0\). By using \eqref{silly formula in text}, \eqref{inproofboundpou} and \((W2)\), we find that there is $C >0$ such that, for all $x \in F_1 \backslash F$,
\begin{align*}
    &e^{Nw(x)}\big\lvert \sum_{j\in\mathbb{N}} \partial^{\alpha}T^m_{y_j}(f)(x) \partial^{\beta}\varphi_j(x)\big\rvert  \\
    & \leq e^{Nw(x)}\sum_{j\in\mathbb{N}}\lvert \partial^{\alpha}T_{y_j}^m (f)(x)-\partial^{\alpha}T_{x^*}^m(f)(x)\rvert \lvert \partial^{\beta} \varphi_j(x)\rvert \\
    &
    \leq Ce^{A_1Nw(x^*)}\sum_{j\in\mathbb{N}}\sum_{\lvert \gamma\rvert \leq m-\lvert \alpha\rvert} \frac{\lvert R_{y_j}^{m}(f)^{(\alpha+\gamma)}(x^*)\rvert}{\gamma!}  \lvert x-x^*\rvert^{\lvert \gamma\rvert} \lvert\partial^{\beta}\varphi_j(x)\rvert \\
  & \leq C |f|_{A_1N,m,B} d(x,F)^{m-|\alpha|} \sum_{j \in \N} \lvert\partial^{\beta}\varphi_j(x)\rvert \\
    & \leq C |f|_{A_1N,m,B} d(x,F)^{m-|\alpha| - |\beta|} \leq   C |f|_{A_1N,m,B}.
\end{align*}
Next, we consider the case \(\beta =0\). Condition \((W3)\) implies that there is  \(B^{\prime} \geq 1\) such that \(\lvert x-y_j\rvert \leq B'\delta(x,F)\leq B'\) for all \(j\in\mathbb{N}\) and \(x\in Q_j^*\). By using \eqref{inproofboundpou} and \((W2)\), we obtain that there is $C >0$ such that, for all $x \in F_1 \backslash F$, 
\begin{align*}
    &e^{Nw(x)}\big\lvert \sum_{j\in\mathbb{N}}\partial^{\alpha}T_{y_j}^m(f)(x) \varphi_j(x) \big\rvert \\
    &   \leq e^{Nw(x)}  \sum_{j\in\mathbb{N}}\sum_{\lvert\gamma\rvert\leq m-\lvert\alpha\rvert}\lvert f^{(\alpha+\gamma)}(y_j)\rvert \frac{\lvert x-y_j\rvert^{\lvert\gamma\rvert}}{\gamma!} \lvert \varphi_j(x)\rvert \leq  C \|f\|_{A_{B'}N,m}.
\end{align*}
\end{proof}
\begin{remark}\label{remark Whitney}
 Set $w= 0$. 
 For later use, we observe that the operator norm of the continuous linear right inverse of the restriction map  $r: \mathcal{K}_w^{m}(\mathbb{R}^d) \to  \mathcal{K}_w^{m}(F)$ constructed in Theorem \ref{weighted Whitney extension theorem} is independent of the closed set $F \subsetneq \R^d$ if \(\{\varphi_j\}_{j\in\mathbb{N}}\), and $\psi$ are chosen suitably (see also \cite[p.~170, Inequality \((4)\)]{Stein}). 
\end{remark}

Next, we treat the case \(m=\infty\). We need the following definition.
\begin{definition}
 Let \(F\subsetneq\mathbb{R}^d\) be closed and let $m \in \N \cup \{ \infty\}$. We define $\mathcal{I}^m_w(F)$ as the kernel of the restriction map  $r: \mathcal{K}^m_w(\R^d) \to \mathcal{K}^m_w(F)$. Thus,
 $$
 \mathcal{I}^m_{w,F} = \{ f \in \mathcal{K}^m_w(\R^d) \mid \partial^\alpha f_{\mid F}= 0, \, \forall \alpha \in \N^d \mbox { with } |\alpha| < m+1\}.
 $$
 We endow  $\mathcal{I}^m_{w,F}$ with the subspace topology induced by $\mathcal{K}^m_w(\R^d)$, making it a Fr\'echet space. We write   $\mathcal{I}_{w,F}  = \mathcal{I}^\infty_{w,F}$.
\end{definition}

\begin{theorem}\label{weighted Whitney C^infty case}
 Let \(F\subsetneq\mathbb{R}^d\) be closed. The restriction map $r: \mathcal{K}_w(\R^d) \to \mathcal{K}_w(F)$ is surjective.
\end{theorem}
\begin{proof}
We will prove this result with the aid of the abstract Mittag-Leffler lemma (Subsection \ref{sect-ML}).  Define  the projective spectra  \(\mathcal{X}=(\mathcal{K}^n_w(\mathbb{R}^d), \rho_m^n)\), with $\rho_m^n: \mathcal{K}^m_w(\mathbb{R}^d) \to \mathcal{K}^n_w(\mathbb{R}^d)$ the inclusion map, and \(\mathcal{Y}=(\mathcal{K}_w^m(F),\sigma_m^n)\), with
\(\sigma_m^n\colon \mathcal{K}_w^m(F)\rightarrow \mathcal{K}_w^n(F), \, (f^{(\alpha)})_{\lvert \alpha\rvert\leq m}\mapsto (f^{(\alpha)})_{\lvert \alpha\rvert\leq n}\).
Consider the morphism \( (r_n) \colon  \mathcal{X}\rightarrow  \mathcal{Y}\), where $r_n: \mathcal{K}^n_w(\R^d) \to \mathcal{K}^n_w(F)$ is the restriction map. Then,  \(\operatorname{Proj} \mathcal{X} = \mathcal{K}_w(\R^d)\),  \(\operatorname{Proj} \mathcal{Y} = \mathcal{K}_w(F)\), and  \(\operatorname{Proj} (r_n)\) is the restriction map $r: \mathcal{K}_w(\R^d) \to \mathcal{K}_w(F)$. Moreover, $\operatorname{ker} (r_n) = ( \mathcal{I}^n_{w,F})\) and \(\operatorname{Proj}  (\mathcal{I}^n_{w,F}) =  \mathcal{I}_{w,F}$. By Theorem \ref{weighted Whitney extension theorem}, $r_n: \mathcal{K}^n_w(\R^d) \to \mathcal{K}^n_w(F)$ is surjective for each $n \in \N$. Hence, in view of Propositions \ref{Mittag-Leffler} and \ref{ML2}, it suffices to show the following approximation property:
\begin{enumerate}

\item[\((AP)\)]
For all \(N\geq 0\),\(n\in\mathbb{N}\) and  \(f\in \mathcal{I}^{n+1}_w(F)\), there is  \(C>0\) such that, for all \(\varepsilon \in (0,1]\), there is \(g \in  \mathcal{I}_w(F)\) with $\vertiii{f-g}_{N,n}\leq C \varepsilon$.
\end{enumerate}
The rest of the proof is devoted to showing \((AP)\). 
Choose a non-negative \(\rho\in \mathcal{D}_{\overline{B}(0,1)}\) with \( \int_{\R^d} \rho(x) \mathrm{d}x=1\) and set \(\rho_{\delta}(x)=\delta^{-d}\rho(x/\delta)\) for  \(\delta>0\). Define  \(\alpha_{\varepsilon}= \chi_{F_{2\varepsilon}}*\rho_{\varepsilon}\) for $\varepsilon \in (0,1]$. Then, \(\operatorname{supp}\alpha_{\varepsilon}\subseteq F_{3\varepsilon}\), $0 \leq \alpha_\varepsilon \leq 1$, \(\alpha_{\varepsilon} = 1\) on \(F_{\varepsilon}\), and, for all \(\alpha \in\mathbb{N}^d\), there is $C >0$ such that
 \[
\lvert\partial^{\alpha}\alpha_{\varepsilon}(x)\rvert \leq \frac{C}{\varepsilon^{|\alpha|}}, \qquad \forall x \in \R^d, \varepsilon \in (0,1].
 \]
Let \(N \geq 0\), \(n\in\mathbb{N}\) and \(f\in \mathcal{I}^{n+1}_w(F)\) be arbitrary. For $\varepsilon \in (0,1]$ and $\delta \in (0,\varepsilon]$, we define \(g_{\varepsilon, \delta}= \rho_{\delta}*((1-\alpha_{\varepsilon})f)\). We first show that $g_{\varepsilon, \delta} \in \mathcal{I}_{w,F}$ for all $\varepsilon \in (0,1]$ and $\delta \in (0,\varepsilon]$.  Since \(\alpha_{\varepsilon} =1\) on \(F_{\varepsilon}\) and $\delta \leq \varepsilon$, we find that $g_{\varepsilon, \delta} \in C^\infty(\R^d)$ and all partial derivatives of \(g_{\varepsilon, \delta}\) vanish on \(F\). For all \(M \geq 0\), \(m\in\mathbb{N}\), \(\varepsilon \in (0,1]\), and \(\delta \leq \varepsilon\), there is $C >0$ such that 
\begin{align*}
    \vertiii{g_{\varepsilon,\delta}}_{M,m}&\leq C \sup_{x\in\mathbb{R}^d,\lvert \alpha\rvert\leq m}e^{Mw(x)} \int_{\mathbb{R}^d}\left\lvert \partial^\alpha \rho\left(\frac{x-y}{\delta}\right)\right\rvert\lvert 1-\alpha_{\varepsilon}(y)\rvert \lvert f(y)\rvert \mathrm{d}y  \\
    &\leq C\sup_{x\in\mathbb{R}^d,\lvert \alpha\rvert\leq m}e^{Mw(x)} \int_{\overline{B}(0,1)}\lvert \partial^\alpha \rho(y)\rvert\lvert f(x-\delta y)\rvert \mathrm{d}y \\
    &\leq C\sup_{x\in\mathbb{R}^d}\int_{\overline{B}(0,1)} e^{A_1Mw(x-\delta y)} \lvert f(x-\delta y)\rvert \mathrm{d}y \leq C \vertiii{f}_{A_1M,0} < \infty.
\end{align*}
Next, we decompose
\[
f -g_{\varepsilon, \delta} = \underbrace{\alpha_{\varepsilon}f}_{(I)} + \underbrace{((1-\alpha_{\varepsilon})f-g_{\varepsilon, \delta})}_{(II)}
\]
and estimate these two parts separately.

\noindent $(I)$ Since all partial derivatives of \(f\) up to order \(n\) vanish  at points in \(F\) and \(\operatorname{supp}\alpha_{\varepsilon}\subseteq F_{3\varepsilon}\),  there is $C >0$ such that, for all $\varepsilon \in (0,1]$,  
    \begin{align*}
        \vertiii{\alpha_{\varepsilon}f}_{N,n} &= \sup_{x\in F_{3\varepsilon}\setminus F,\lvert\alpha\rvert\leq n} e^{Nw(x)}\left\lvert \sum_{\beta\leq \alpha}\binom{\alpha}{\beta} (\partial^{\alpha-\beta}\alpha_{\varepsilon})(x) \partial^\beta f(x) \right\rvert \\
        &\leq C \sup_{x\in F_{3\varepsilon}\setminus F,\lvert \alpha\rvert\leq n}e^{Nw(x)}\sum_{\beta\leq \alpha} \varepsilon^{-\lvert\alpha\rvert+\lvert\beta\rvert} \lvert \partial^\beta f(x) \rvert .\\
    \end{align*}
    Let $x \in F_{3\varepsilon}\setminus F$ and $\beta \in \N^d$ with $|\beta| \leq n$ be arbitrary. Pick \(x^*\in F\) with \(\lvert x-x^*\rvert = d(x,F)\). As all partial derivatives of \(f\) up to order \(n\) vanish  at $x^*$, Taylor's theorem yields that there is $\xi_{x,\beta} \in [x,x^*]$ with 
        \[
  \partial^\beta f(x) = \sum_{\lvert\gamma\rvert=n+1-\lvert\beta\rvert} \frac{\partial^{\beta+\gamma} f(\xi_{x,\beta})}{\gamma!}(x-x^*)^{\gamma}. 
    \]
    Since \(\lvert x-\xi_{x,\beta}\rvert\leq \lvert x-x^*\rvert=d(x,F)\leq 3\varepsilon\), we can continue the above estimate with
    \begin{align*}
    \vertiii{\alpha_{\varepsilon}f}_{N,n}&\leq C  \sup_{x\in F_{3\varepsilon}\setminus F,\lvert \alpha\rvert\leq n} e^{Nw(x)}\sum_{\beta\leq \alpha} \sum_{\lvert\gamma\rvert=n+1-\lvert\beta\rvert} \varepsilon^{n+1-\lvert\alpha\rvert} \lvert \partial^{\beta+\gamma}f (\xi_{x,\beta})\rvert \\
    &\leq C \vertiii{f}_{A_3N,n+1} \varepsilon \leq C\varepsilon.
        \end{align*}
$(II)$ Set \(h_\varepsilon =(1-\alpha_{\varepsilon})f\). Via a first order Taylor expansion of \(h_\varepsilon\), we obtain that there is $C >0$ such that, for all $\varepsilon \in (0,1]$ and $\delta \in (0,\varepsilon]$,  

\begin{align*}
&\vertiii{(1-\alpha_{\varepsilon})f-g}_{N,n}\leq \sup_{x\in\mathbb{R}^d,\lvert \alpha \rvert\leq n}e^{Nw(x)}\int_{\overline{B}(0,1)}\rho(y) \lvert \partial^{\alpha}h_\varepsilon(x-\delta y)-\partial^{\alpha}h_\varepsilon(x)\rvert \mathrm{d}y\\
    &\leq \delta \sup_{x\in\mathbb{R}^d,\xi\in\overline{B}(x,\delta),\lvert \alpha\rvert \leq n}e^{Nw(x)}\sum_{j=1}^d \lvert (\partial_j\partial^{\alpha}h_\varepsilon)(\xi)\rvert  \\
    &\leq C\delta \sup_{x\in\mathbb{R}^d,\xi\in \overline{B}(x,\delta),\lvert \alpha\rvert\leq n}e^{Nw(x)}\sum_{\lvert \beta\rvert=\lvert \alpha\rvert+1}\sum_{\gamma \leq \beta}\binom{\beta}{\gamma} \lvert \partial^{\beta-\gamma}(1-\alpha_{\varepsilon})(\xi)\rvert \lvert (\partial^{\gamma}f)(\xi)\rvert \\
    &\leq C  \delta \varepsilon^{-n-1}.
    \end{align*}
Finally, set $\delta_{\varepsilon} = \varepsilon^{n+2}$ and $g_\varepsilon = g_{\delta_\varepsilon, \varepsilon} \in \mathcal{I}_{w,F}$. By combining $(I)$ and $(II)$, we get that there is  \(C>0\) such that $\vertiii{f-g_\varepsilon}_{N,n}\leq C \varepsilon$ for all \(\varepsilon \in (0,1]\).
\end{proof}
\section{A characterization of the extension property in terms of \((DN)\)}\label{weighted Mityagin}
Let  \(F\subsetneq \mathbb{R}^d\) be closed and let \(m\in\mathbb{N} \cup \{\infty\}\). From the previous section, we know that the restriction map  $r: \mathcal{K}^m_w(\R^d) \to \mathcal{K}^m_w(F)$ is always surjective. If $m \in \N$, we also showed that this map  has a continuous linear right inverse.  We now study the latter property in the case $m = \infty$.

\begin{definition}  Let $F \subsetneq \R^d$ be closed. The space $\mathcal{K}_w(F)$ is said to have the \emph{extension property}  if the restriction map  
$r: \mathcal{K}_w(\R^d) \to \mathcal{K}_w(F)$ admits a continuous linear right inverse.
\end{definition}
Our main goal in this section is to show that $\mathcal{K}_w(F)$ has the  extension property if and only if it satisfies the linear topological invariant $(DN)$. The necessity of this condition shall easily follow from the fact that \((DN)\) is inherited by closed subspaces. The proof of the sufficiency shall be more involved. We shall apply the Vogt-Wagner splitting theorem (Proposition \ref{Vogt-Wagner}) to the surjective map $r: \mathcal{K}_w(\R^d) \to \mathcal{K}_w(F)$. We start by showing that \(\operatorname{ker}r=\mathcal{I}_{w,F}\) satisfies condition $(i)$ in this result.
\begin{lemma}\label{lemma sequence spaces}
     Let \(F \subsetneq \mathbb{R}^d\) be closed. Then, \(\mathcal{I}_{w,F}\) is isomorphic to a K\"othe sequence space \(\lambda^{\infty}(A)\) that has \((\Omega)\).
\end{lemma}
\begin{proof}
Let \( \{Q_j\}_{j\in\mathbb{N}}\) be a modified Whitney covering of \(\mathbb{R}^d\setminus F\). We write $x_j = c(Q_j)$, \(\ell_j  = \ell(Q_j) \), and  \(\ell_j^* = \ell(Q_j^*)\).
Given a Fréchet space \(E\) with a fundamental system of seminorms \(\{\|\cdot\|_k \mid  k\in \mathbb{N}\}\), we define the vector-valued sequence space \[H_{\infty,w,\ell}(E) := \{x=(x_j)_{j\in\mathbb{N}}\in E^{\mathbb{N}} \mid  \bm{\lvert} x\bm{\rvert}_{N,p,k}=\sup_{j\in\mathbb{N}}\ell_j^{-p} e^{Nw(x_j)}\|x_j\|_k<\infty, \forall N,p \geq 0 ,k\in\mathbb{N}\},\] and endow it with the Fréchet space topology generated by the family of  seminorms \(\{ \bm{|} \cdot \bm{|}_{N,p,k} \mid N,p \geq 0,k\in\mathbb{N}\}\).
   Note that    $H_{\infty,w,\ell}(s) \cong \lambda^\infty(A)$, for some matrix of the form $A = (a_i^j)_{i,j \in \N}$ with $a_i \geq 1$ for all $i \in \N$. Hence, by Corollary \ref{omega sequence space example}, it suffices to show that 
   \(
    \mathcal{I}_{w,F}\cong H_{w,\infty,\ell}(s).  
    \)
  To show this, we adapt the technique from \cite[Theorem 4.1]{Vogt1983}. By the Vogt-Pełczyński decomposition method \cite[Proposition 1.2]{Vogt1983}, it is enough to show that \(\mathcal{I}_{w,F}\) is isomorphic to a complemented subspace of \(H_{\infty, w,\ell}(s)\) and vice versa. These two statements are shown separately below. 
 \newline
 \emph{(I) \(H_{w,\infty,\ell}(s)\) is isomorphic to a complemented subspace of \(\mathcal{I}_{w,F}\).} Set \(K=[-1/4,1/4]^d\) and \(X=\mathcal{E}(K)\).  Since \(X\cong s\) (see e.g.\ \cite[Theorem 2.4]{Vogt1983}), we find that \(H_{w,\infty,\ell}(X) \cong H_{w,\infty,\ell}(s)\). Hence, it suffices to show that \(H_{w,\infty,\ell}(X)\) is isomorphic to a complemented subspace of \(\mathcal{I}_{w,F}\). The restriction map \( \mathcal{D}_{[-1/2,1/2]^d}  \to X \)  has a continuous linear right inverse $E: X \to  \mathcal{D}_{[-1/2,1/2]^d}$ (see e.g.\ \cite[Example 3.13]{Frerick}). Define \(A_j(g)(x)=g(x_j+\ell_jx)\) for  \(g\in C^{\infty}(\mathbb{R}^d)\) and \(j\in\mathbb{N}\). We introduce the linear maps
    \begin{align*}
    &\Phi\colon H_{\infty,w,\ell}(X)\rightarrow \mathcal{I}_{w,F}, \, (f_j)_{j\in\mathbb{N}}\mapsto \begin{cases}
    \sum_{j\in\mathbb{N}}A_j^{-1}(E(f_j))(x) &\text{ if } x\in \mathbb{R}^d\setminus F,\\
   0 &\text{ if }x\in F,
    \end{cases} \\
     &\Psi\colon \mathcal{I}_{F,w}\rightarrow H_{\infty,w,\ell}(X), \, f\mapsto ((A_jf)_{\vert K})_{j\in\mathbb{N}},
    \end{align*}
    where the restriction $ \cdot \mid_{K}$ is meant in the sense of jets. We claim that the maps  \(\Psi\) and \(\Phi\) are well-defined and continuous.  Since then \(\Psi\circ \Phi=\operatorname{id}_{H_{\infty,w,l}(X)} \), this would imply the result.
  
    We first treat  \(\Phi\). For every $n \in \N$ there are $m(n) \in \N$ and $C >0$ such that  \(\vertiii{E(f)}_{0,n}\leq C \|f\|_{K,m(n)}\) for all \(f\in X\), where we used that the topology of $X$ is solely generated by the family of sup-norms \(\{\| \cdot\|_{K,k} \mid k\in\mathbb{N}\}\) as follows from condition \eqref{classical distance cond}.   
  We find that, for all $N \geq 0$, $\alpha \in \N^d $,  there is $C >0$ such that,  for all \(f=(f_k)_{k\in\mathbb{N}}\in H_{\infty,w,\ell}(X)\), $j \in \N$, and $x \in Q_j$, 
\begin{align*}
    e^{Nw(x)}
    \lvert \partial^{\alpha}\Phi(f)(x)\rvert &\leq e^{Nw(x)} \ell_{j}^{-n} \lvert \partial^{\alpha}E(f_{j})(l_j^{-1}(x-x_j))\rvert\\
    &\leq C e^{A_{\frac{\sqrt{d}}{2}}Nw(x_{j})}\ell_{j}^{-n} \vertiii{E(f_j)}_{0,\lvert \alpha\rvert} \\
    &\leq   C e^{A_{\frac{\sqrt{d}}{2}}Nw(x_{j})}\ell_{j}^{-n} \|f_j\|_{K,m(|\alpha|)}.
    \end{align*}
  Now take $j \in \N$ with $\ell_j <1$. Then,  \(\ell_j\leq \operatorname{diam}Q_j\leq d(x,F)\). Hence, from the previous estimate with \(N=0\), we deduce that   
   \[\lvert \partial^{\alpha}\Phi(f)(x)\rvert 
    \leq C   d(x,F)^2 \sup_{k\in\mathbb{N}} e^{A_{\frac{\sqrt{d}}{2}}Nw(x_{k})} \ell_k^{-n-2}\|f_k\|_{m(\lvert \alpha\rvert),K}.\] Taking \(d(x,F)\to0\), we see that all partial derivatives of \(\Phi(f)\) exist and vanish at the boundary of \(F\). Combining this with the above estimate, we obtain that \(\Phi\) is well-defined and continuous.
    
   Next, we consider \(\Psi\). To this end, define the set of indices \(\mathcal{J}=\{j\in\mathbb{N} \mid \ell_j<1\}\)     and note that \(\lvert x\rvert \leq \frac{\sqrt{d}}{4}\) for all \(x\in K\).  

    Let $N, p \geq 0, n \in \N$  be arbitrary.  There is $C>0$ such that, for all  \(f\in \mathcal{I}_{w,F}\),
    \begin{align*}
        \sup_{j\in\mathbb{N}}\ell_j^{-p} e^{Nw(x_j)}\|A_j(f)\|_{K,n} & = \sup_{j\in\mathbb{N},x\in K,\lvert \alpha\rvert\leq n}\ell_j^{\lvert \alpha\rvert -p}e^{Nw(x_j)}\lvert \partial^\alpha f(x_j+l_jx)\rvert \\
        &\leq \sup_{j\in\mathcal{J},x\in K, \lvert \alpha\rvert\leq n}\ell_j^{\lvert\alpha\rvert-p}e^{Nw(x_j)}\lvert \partial^\alpha f(x_j+l_jx)\rvert \\
        &+C \sup_{j\in\mathbb{N}\setminus \mathcal{J}, x\in K,\lvert \alpha\rvert\leq n}e^{A_{\frac{\sqrt{d}}{4}}Nw(x_j+l_jx)}\lvert \partial^\alpha f (x_j+l_jx)\rvert  \\
        &\leq  C \vertiii{f}_{A_{\frac{\sqrt{d}}{4}}N,n} + \sup_{j\in\mathcal{J},x\in K,\lvert \alpha\rvert\leq n}\ell_j ^{\lvert \alpha\rvert-p}e^{Nw(x_j)}\lvert \partial^\alpha f (x_j+l_jx)\rvert .
    \end{align*}
For  \(j\in \mathcal{J}\) and \(x\in K\), take  \((x_j + \ell_jx)^*\in F\) such that \(\lvert (x_j+\ell_jx)-(x_j+\ell_jx)^*\rvert=d(x_j+\ell_jx,F)\leq \operatorname{diam}Q_j+d(Q_j,F)\leq 5\sqrt{d}\ell_j\). Fix $\alpha \in \N^d$ with $\lvert \alpha\rvert\leq p$. Since all partial derivatives of \(f\) vanish at \((x_j+l_j)^*\), we find via Taylor's theorem that there is $C >0$ such that
    \begin{align*}
    \lvert \partial^\alpha f(x_j+\ell_jx)\rvert &\leq \sum_{\lvert \beta\rvert =p-\lvert \alpha\rvert} \frac{1}{\beta!}d(x_j+l_jx,F)^{p-\lvert \alpha\rvert} \sup_{z\in [x_j+l_jx,(x_j+l_jx)^*]} \lvert \partial^{\alpha+\beta}f(z)\rvert\\
    &\leq C \ell_j^{p-\lvert \alpha\rvert} \sup_{z\in \overline{B}(x_j+l_jx,5\sqrt{d}),\lvert \gamma \rvert  \leq p}\lvert \partial^\gamma f(z)\rvert,
    \end{align*}
        Using the previous estimate, we get that there is $C >0$ such that
    \begin{align*}
        \sup_{j\in\mathbb{N}}\ell_j^{-p}e^{Nw(x_j)}\|A_j(f)\|_{K,n} & \leq C ( \vertiii{f}_{A_{\frac{\sqrt{d}}{4}}N,n}  + \sup_{j\in\mathcal{J},z\in \overline{B}(x_j+l_jx,5\sqrt{d}),\lvert \gamma\rvert\leq \max\{p,n\}} e^{Nw(x_j)}\lvert \partial^{\gamma} f(z)\rvert ) \\
        &\leq  C ( \vertiii{f}_{A_{\frac{\sqrt{d}}{4}}N,n}  + \sup_{z\in\mathbb{R}^d,\lvert \gamma\rvert \leq \max\{p,n\}}e^{A_{\frac{21\sqrt{d}}{4}}Nw(z)}\lvert f^{(\gamma)}(z)\rvert ) \\
        &\leq C  \vertiii{f}_{A_{\frac{21\sqrt{d}}{4}}N,\max\{p,n\}}.
    \end{align*}
 This shows that  \(\Psi\) is well-defined and continuous.  \newline
 \emph{(II) \(\mathcal{I}_{w,F}\) is isomorphic to a complemented subspace of \(H_{w,\infty,\ell}(s)\).}  Set \(X= \mathcal{D}_{[-1/2,1/2]^d}\).  Since  \(X\cong s\) (see e.g.\ \cite[Theorem 2.3]{Vogt1983}), it holds that \(H_{w,\infty,\ell}(X) \cong H_{w,\infty,\ell}(s) \). Hence, it suffices to show that \(\mathcal{I}_{w,F}\) is isomorphic to a complemented subspace of  \(H_{w,\infty,\ell}(X)\). Define \(A_j^*(g)(x)=g(x_j+l_j^*x)\) for  \(g\in C^{\infty}(\mathbb{R}^d)\) and \(j\in\mathbb{N}\). Choose a  partition of the unity $(\varphi_j)_{j \in \N}$ of $\R^d \backslash F$ with $\varphi_j \in C^\infty(\R^d)$ and  $\operatorname{supp} \varphi_j \subseteq Q^*_j$ for all $j \in \N$ that satisfies \eqref{pou-cond}. Define the linear maps
    \begin{align*}
        &\tilde{\Phi}\colon H_{\infty,w,l}(X) \rightarrow \mathcal{I}_{F,w}, \, (f_j)_{j\in\mathbb{N}}\mapsto \begin{cases}
            \sum_{j\in\mathbb{N}}{A_j^*}^{-1}(f_j)(x) &\text{ if } x\in \mathbb{R}^d\setminus F, \\
             0 &\text{ if }x\in F,
        \end{cases}\\
        &\tilde{\Psi}\colon \mathcal{I}_{F,w} \rightarrow H_{\infty,w,l}(X), \, f\mapsto (A_j^*(\varphi_jf))_{j\in\mathbb{N}}.
    \end{align*}
  Arguing as in part (I), one can show that the maps $\tilde{\Phi}$ and $\tilde{\Psi}$ are well-defined and continuous (cf.\ \cite[Theorem 4.1]{Vogt1983}). Since  \(\tilde{\Phi}\circ \tilde{\Psi}= \operatorname{id}_{\mathcal{I}_{F,w}}\),  this shows the result.
    \end{proof}

    We are now able to state the main result of this section.
\begin{theorem}\label{Whitney (DN)}
Let \(F\subsetneq \mathbb{R}^d\)  be closed. The space \(\mathcal{K}_w(F)\) has the extension property if and only if it has \((DN)\).
\end{theorem}
\begin{proof}
\(\Longrightarrow:\) If \(\mathcal{K}_w(F)\) has the extension property, it is isomorphic  to a complemented subspace of \(\mathcal{K}_w(\mathbb{R}^d)\). The latter space has \((DN)\) \cite[p.~11-12]{Vogt1983}. Since \((DN)\) is inherited by closed subspaces, we get that \(\mathcal{K}_w(F)\) has \((DN)\) as well. \\
\(\Longleftarrow:\)
This direction follows by combining Theorem \ref{lemma sequence spaces} with Proposition \ref{Vogt-Wagner}.
\end{proof}

\begin{remark}

    If $\mathcal{K}_w(\R^d)$ is nuclear, one could use the Vogt-Wagner splitting theorem for nuclear Fr\'echet spaces \cite[Theorems 1.8, 3.8 (iv), and 5.1]{Vogt Ext^1}   to show the $\Longleftarrow$--direction in Theorem \ref{Whitney (DN)}. 
    In such a case, one only needs to show that $\mathcal{I}_{w,F}$ has $(\Omega)$, and not that it is isomorphic to a K\"othe sequence space $\lambda^\infty(A)$. If \(w\) is radial and non-decreasing, i.e., \(w(x)=\tau(\lvert x\rvert)\), \(x\in\mathbb{R}^d\), for some non-decreasing \(\tau\colon \mathbb{R}\rightarrow [0,\infty)\), this can be done using a technique similar to the one used in the proof of Theorem \ref{weighted Whitney extension theorem}.  However,  $\mathcal{K}_w(\R^d)$ is nuclear if and only if $\int_{\R^d} e^{-Nw(x)} {\rm d} x < \infty$ for some $N \geq 0$  \cite[p.\ 181]{G-S3}, e.g.\  $\mathcal{B}(\R^d)$ is not nuclear.  This is the reason why we use the splitting theorem for $\ell^\infty$-type K\"othe sequence spaces.
    \end{remark}

By Theorem \ref{Whitney (DN)}, \(\mathcal{K}_w(F)\)  has the extension property if it  has $(DN)$. In the next two results, we  relax this condition by  showing that \(\mathcal{K}_w(F)\)  has the extension property if certain weighted sup-norms along the boundary of $F$ satisfy a \((DN)\)-type inequality on \(\mathcal{K}_w(F)\); in particular, we do not have to consider the  weighted Whitney-seminorms. 
For \(N\geq 0,n\in\mathbb{N}\), we write
 \[
 p_{N,n}:= \max\{\|\cdot\|_{N,n}, \max_{k\leq n}\lvert\cdot\rvert_{N,k}\}. 
\]
\begin{lemma}\label{(DN) without Whitney norms}
    Let \(F\subsetneq \mathbb{R}^d\) be closed. Suppose there are \(\delta \in (0,1)\) and \(N \geq 0,n\in\mathbb{N}\) such that, for all \(M\geq N\) and  \(m\geq n\), there are \(K \geq M\), \(k \geq m\), and \(C>0\) with 
    \begin{equation}\label{DN inequality without Whitney norms}
    \|f\|_{M,m}\leq Cp_{K,k}(f)^{\delta} p_{N,n}(f)^{1-\delta}, \quad \forall f\in \mathcal{K}_w(F).
    \end{equation}
    Then, \(\mathcal{K}_w(F)\) has \((DN)\).
\end{lemma}
\begin{proof}
Define $B$ as the set consisting of all  \(f  \in\mathcal{K}_w(F)\) with \(p_{N,n}(f)=1\). 
Let $M \geq N$ and $m \geq n$ be arbitrary. It suffices to show that there are $K \geq M, k \geq m$, and $C >0$ such that
$$
|f|_{M,m} \leq Cp_{K,k}(f)^{\frac{1+\delta}{2}}, \qquad \forall f \in B.
$$
By Theorem \ref{weighted Whitney extension theorem}, there is a continuous linear map $E: \mathcal{K}_w^{3m}(F) \to \mathcal{K}_w^{3m}(\R^d)$ with  $\partial^\alpha E(f)_{\mid F} = f^{(\alpha)}$ for all $f \in  \mathcal{K}_w^{3m}(F)$ and \(\alpha\in\mathbb{N}^d\) with $|\alpha| \leq 3m$. Choose $K_1 \geq 0$ and $C >0$ such that
$$
\vertiii{E(f)}_{A_1M,3m} \leq C p_{K_1,3m}(f), \qquad \forall f \in  \mathcal{K}_w^{3m}(F).
$$
The assumption \eqref{DN inequality without Whitney norms} yields that there are $K_2 \geq A_1M$, $k \geq 3m$, and $C >0$ such that
 \begin{equation}\label{(DN) for sup norms}
 \|f\|_{A_1M,3m}\leq Cp_{K_2,k}^{\delta}(f), \quad \forall f \in B.
 \end{equation}
 Set $K = \max\{K_1, K_2\}$. We need to show that there is $C >0$ such that, for all $x,y \in F$, $0 < |x-y| \leq 1,$ and $|\alpha| \leq m$,
 \begin{equation}\label{TP43}
  e^{Mw(x)}\lvert R_y^{m}(f)^{(\alpha)}(x)\rvert \leq C \lvert x-y\rvert^{m-\lvert \alpha\rvert}p_{K,k}(f)^{\frac{1+\delta}{2}}, \qquad \forall f \in B.
\end{equation}
For \(\lvert \alpha\rvert = m\), the above inequality follows from \eqref{(DN) for sup norms}, \(\delta \leq (1+\delta)/2\), and \(p_{K,k}(f)\geq p_{N,n}(f)=1\). From now on, we assume that \(\lvert \alpha\rvert<m\) and fix \(x,y\in F\) with \(0<\lvert x-y\rvert\leq 1\). We distinguish two cases. \\
 \emph{Case 1: $|x-y|^{m-|\alpha|} \leq p_{K,k}(f)^{\frac{\delta-1}{2}}$}. Set $g = E(f)$.
Taylor's theorem implies that there is \(z\in[x,y]\) such that
 \begin{align*}
 R^m_y(f)^{(\alpha)}(x)&= \sum_{\lvert \beta\rvert=m-\lvert \alpha\rvert} \frac{\partial^{\alpha + \beta} g(z)-f^{(\alpha+\beta)}(y)}{\beta!}(x-y)^{\beta}\\
 &= \sum_{\lvert \beta\rvert=m-\lvert\alpha\rvert} (\partial ^{\alpha+\beta} T_y^{3m-2\lvert\alpha\rvert}(f)(z)+R_y^{3m-2\lvert \alpha\rvert} (g)^{(\alpha+\beta)}(z)-f^{(\alpha+\beta)}(y))\frac{(x-y)^{\beta}}{\beta!}.
  \end{align*}
Fix $\beta \in \N^d$ with $|\beta | =  m-\lvert\alpha\rvert$.  Another application of Taylor's theorem gives that there is $\xi \in [z,y]$ such that
  $$
  R_y^{3m-2\lvert \alpha\rvert}(g)^{(\alpha+\beta)}(z) = \sum_{\lvert \gamma \rvert=2(m-|\alpha|)}  \frac{\partial^{\alpha+\beta + \gamma} g(\xi) - \partial^{\alpha+\beta + \gamma} g(y)}{\gamma!}(z-y)^{\gamma}.
  $$
Since \(\lvert x-z\rvert \leq \lvert x-\xi\rvert \leq \lvert x-y\rvert \leq 1\), we obtain from \eqref{(DN) for sup norms} that there is $C >0$ such that
$$
e^{Mw(x)}\lvert \partial^{\alpha+\beta} T_y^{3m-2\lvert\alpha\rvert}(f)(z)\rvert \leq C\|f\|_{A_1M,3m}\leq Cp_{K,k}^{\delta}(f),
$$
 $$
 \frac{e^{Mw(x)}\lvert R_y^{3m-2\lvert \alpha\rvert}(g)^{(\alpha+\beta)}(z)\rvert}{\lvert x-y\rvert^{2(m-\lvert\alpha\rvert)}}
    \leq C\vertiii{g}_{A_1M,3m}  \leq C p_{K,k}(f),
$$
and 
\[
e^{Mw(x)}\lvert f^{(\alpha+\beta)}(y)\rvert\leq C \|f\|_{A_1M,m}\leq Cp_{K,k}^{\delta}(f).
\]
As \(\lvert x-y\rvert^{2(m-\lvert\alpha\rvert)} \leq p_{K,k}(f)^{\delta-1}\), we get that there is $C >0$ such that
\begin{equation*}
e^{Mw(x)}\lvert R_y^{m}(f)^{(\alpha)}(x)\rvert \leq C \lvert x-y\rvert^{m-\lvert\alpha\rvert}  p^\delta_{K,k}(f).
\end{equation*}
This implies \eqref{TP43} because \(p_{K,k}(f)\geq p_{N,n}(f)=1\) and \(\delta \leq (1+\delta)/2\). \\
\emph{Case 2: $|x-y|^{m-|\alpha|} > p_{K,k}(f)^{\frac{\delta-1}{2}}$}. By \eqref{(DN) for sup norms}, we find  that there is $C >0$ such that
\begin{align*}
e^{Mw(x)} |R_y^{m}(f)^{(\alpha)}(x)| &\leq C \| f\|_{A_1M,m} \leq \lvert x-y\rvert^{m-\lvert\alpha\rvert} p_{K,k}(f)^{\frac{1-\delta}{2}}\|f\|_{A_1M,3m} \\ &\leq C  \lvert x-y\rvert^{m-\lvert\alpha\rvert} p_{K,k}(f)^{\frac{1+\delta}{2}}.
\end{align*}
\end{proof}
\begin{theorem}\label{DN along boundary}
    Let \(F\subsetneq\mathbb{R}^d\) be closed. Suppose there are \(\delta \in (0,1)\) and \(N \geq 0,n\in\mathbb{N}\) such that, for all \(M\geq N\) and \(m\geq n\), there are \(K\geq M\), \(k\geq m\), and \(C>0\) such that
    \[
    \sup_{x\in \partial F, \lvert \alpha\rvert\leq m}e^{Mw(x)}\lvert f^{(\alpha)}(x)\rvert \leq Cp_{K,k}(f)^{\delta}p_{N,n}(f)^{1-\delta},\quad \forall f \in  \mathcal{K}_w(F).
    \]
    Then, \(\mathcal{K}_w(F)\) has the extension property.
\end{theorem}
\begin{proof}
By Theorem \ref{Whitney (DN)}, it is enough to show that  \(\mathcal{K}_w(F)\) has $(DN)$. 
As before, we define $B$ as the set consisting of all  \(f  \in\mathcal{K}_w(F)\) with \(p_{N,n}(f)=1\). Fix \(\sigma\in (\max\{\delta,1/2\},1)\). Let $M \geq N$ and $m > n$ be arbitrary.
Due to Lemma \ref{(DN) without Whitney norms} and our assumption, it suffices to prove that there are $K \geq M, k \geq m$, and $C >0$ such that
$$
   \sup_{x\in F \backslash \partial F, \lvert \alpha\rvert\leq m}e^{Mw(x)}\lvert f^{(\alpha)}(x)\rvert \leq Cp_{K,k}(f)^\sigma, \qquad \forall f \in B.
$$
The assumption yields that there are \(k> 2m\), \(K\geq MkA_{\sqrt{d}}/m\), and \(C>0\) such that
\begin{equation}
\label{DNbdinproof}
    \sup_{x\in \partial F, \lvert \alpha\rvert\leq 2m}e^{A_{\sqrt{d}}Mw(x)}\lvert f^{(\alpha)}(x)\rvert \leq Cp_{K,k}(f)^{\delta},\quad \forall f \in  B.
  \end{equation}
  Choose \(k>2m\) and \(K>MkA_{\sqrt{d}}/m\) such that \eqref{DNbdinproof} holds. By possibly enlarging $k$, we may assume that $\sigma \geq \frac{1}{2} + \frac{m}{2k}$. Given $x \in \R^d$ and $\varepsilon >0$, we define \( |x|_{\infty}=\max_{1\leq j\leq d}\lvert x_j\rvert\) and write $Q_{x,\varepsilon}$ for cube with center $x$ and side length $2\varepsilon$.  
 For $x \in  F \backslash \partial F$, we write $ \varepsilon_x = \inf_{y\in\partial F}|y-x|_{\infty}\). The multidimensional version of Gorny's inequality from \cite[Example 3.13]{Frerick} implies that there is $C >0$ such that, for all $x \in F \backslash \partial F$, $\alpha \in \N^d$ with $|\alpha| \leq m$, and  $\varepsilon \leq \varepsilon_x$,  
 \begin{equation}\label{Gorny}
\lvert f^{(\alpha)}(x)\rvert \leq \|f\|_{Q_{x,\varepsilon},m}\leq C {\varepsilon}^{-m}\|f\|_{Q_{x,\varepsilon}, k}^{\frac{m}{k}},  \qquad \forall f \in B,
\end{equation}
where we used that  \(\|f\|_{Q_{x,\varepsilon}, 0}\leq p_{N,n}(f)=1\) for $f \in B$.
Let $f \in B$, $x \in F \backslash \partial F$, and $\alpha \in \N^d$ with $|\alpha| \leq m$ be arbitrary. We distinguish two cases. \\
\emph{Case 1: $\varepsilon_x \geq 1$}. Inequality \eqref{Gorny} with $\varepsilon = 1$ yields that there is $C >0$ such that
$$
e^{Mw(x)}\lvert f^{(\alpha)}(x)\rvert \leq C\|f\|_{K,k}^{\frac{m}{k}}\leq Cp_{K,k}(f)^{\sigma},
$$
where we used that $\sigma\geq 1/2\geq m/k$ and  \(p_{K,k}(f) \geq p_{N,n}(f)=1\).  \\
\emph{Case 2: $\varepsilon_x < 1$}. Pick $y \in \partial F$ such that $|x-y|_\infty=  \varepsilon_x$. Theorem \ref{Whitney extension theorem} and the mean value theorem imply that
$$ 
\sup_{z \in [x,y]}\lvert f^{(\alpha)}(z)\rvert \leq \lvert f^{(\alpha)}(y)\rvert + d\varepsilon_x \sup_{\lvert \beta\rvert =\lvert \alpha\rvert+1,\xi \in [x,y]}\lvert f^{(\beta)}(\xi)\rvert.
$$
Repeating this reasoning $m$ times, we get that there is $C >0$ such that
$$
\lvert f^{(\alpha)}(x)\rvert  \leq \sup_{z \in [x,y]}\lvert f^{(\alpha)}(z)\rvert \leq C(\max_{|\beta| \leq 2m}\lvert f^{(\beta)}(y)\rvert + \varepsilon^m_x \sup_{\lvert \beta\rvert \leq 2m,\xi \in [x,y]}\lvert f^{(\beta)}(\xi)\rvert).
$$
Hence, by \eqref{DNbdinproof}, there is $C >0$ such that
$$
e^{Mw(x)}\lvert f^{(\alpha)}(x)\rvert \leq  C(p_{K,k}(f)^\delta+ \varepsilon^m_x  \| f \|_{A_{\sqrt{d}}M,2m}). 
$$
The previous inequality and \eqref{Gorny} with $\varepsilon = \varepsilon_x$ give that there is $C >0$ such that
\begin{align*}
    e^{Mw(x)}\lvert f^{(\alpha)}(x)\rvert &\leq C\min\{\varepsilon_x^{-m}e^{Mw(x)}\|f\|_{Q_{x,\varepsilon_x},k}^{\frac{m}{k}}, p_{K,k}(f)^\delta+ \varepsilon^m_x  \| f \|_{A_{\sqrt{d}}M,2m}\}\\
    &\leq  Cp_{K,k}(f)^\delta +C\min\{\varepsilon_x^{-m} \|f\|_{K,k}^{\frac{m}{k}}, \varepsilon_x^{m}  \| f \|_{K,k}\}.
\end{align*}
Since \(\min\{\rho a,\rho^{-1}b\}\leq \sqrt{ab}\) for all \(a,b\geq 0\) and \(\rho>0\), we find that there is $C >0$ such that
$$
    e^{Mw(x)}\lvert f^{(\alpha)}(x)\rvert \leq   Cp_{K,k}(f)^\delta + C \| f \|_{K,k}^{\frac{1}{2}+\frac{m}{2k}} \leq Cp_{K,k}(f)^\sigma,
$$
where we used that $\sigma \geq \max\{ \delta, \frac{1}{2}+ \frac{m}{2k} \}$ and $p_{K,k}(f) \geq p_{N,n}(f) = 1$.
\end{proof}
Let $F \subsetneq \R^d$ be closed. Recall that $\mathcal{E}(F)$ is said to have the \emph{extension property} if  the restriction map $r: C^\infty(\R^d) \to \mathcal{E}(F)$ admits a continuous linear right inverse. Our next goal is to show that \(\mathcal{E}(F)\) has the extension property if \(\mathcal{K}_w(F)\) does.

For \(K\subseteq \mathbb{R}^d\) compact, we define 
\[\mathcal{D}(K,F):=\{f \in \mathcal{E}(F)\mid \operatorname{supp}f^{(\alpha)}\subseteq K\cap F, \forall \alpha\in\mathbb{N}^d\},\] and endow it with the subspace topology induced by \(\mathcal{E}(F)\).
\begin{theorem}\label{connection}
Let \(F\subsetneq \mathbb{R}^d\) be closed. If  \(\mathcal{K}_w(F)\) has the extension property, then so has $\mathcal{E}(F)$.
\end{theorem}
\begin{proof}
By \cite[Satz 2.6]{Tidten},  it suffices to show that $\mathcal{D}(K,F)$ has $(DN)$ for all $K \subseteq F$ compact. Theorem \ref{Whitney (DN)} yields that \(\mathcal{K}_w(F)\) has \((DN)\). Since \(\mathcal{D}(K,F)\) is a closed subspace of \(\mathcal{K}_w(F)\), we get that \(\mathcal{D}(K,F)\) has \((DN)\) as well.
\end{proof}
 \begin{remark}
 In Section \ref{sect-examples}, we shall see examples of closed sets $F \subsetneq \R^d$ such that  
 \(\mathcal{E}(F)\) has the extension property, but \(\mathcal{K}_w(F)\) does not.
  \end{remark}
Given two weight functions $w_1$ and $w_2$, we write \(w_1\preccurlyeq w_2\) to indicate that there are \(A,D> 1\) such that \(w_1(x)\leq Aw_2(x)+ \log D\) for all \(x\in\mathbb{R}^d\). Along the same lines as in Theorem \ref{connection}, we now show that \(\mathcal{K}_{w_2}(F)\) has the extension property if \(\mathcal{K}_{w_1}(F)\) does. To this end, we show that $(DN)$ for \(\mathcal{K}_w(F)\) is equivalent to a family of local $(DN)$-type inequalities that are uniform with respect to $w$; this may be considered as a global weighted version of \cite[Satz 2.6]{Tidten} (see also the proof of Theorem \ref{connection}).

\begin{proposition}\label{lemma local DN}
    Let \(F\subsetneq\mathbb{R}^d\) be closed. Then, \(\mathcal{K}_w(F)\) has \((DN)\) if and only if there are \(\delta \in (0,1)\) and \(n\in\mathbb{N}\) such that, for all \(m\geq n\), there are \(k\geq m\), $K \geq 0$, and \(C>0\) such that, for all $x \in \partial F$,
        \begin{equation}\label{local DN boundary}
    \max_{\lvert\alpha\rvert\leq m}\lvert f^{(\alpha)}(x)\rvert \leq Ce^{Kw(x)}p_{0,k}(f)^{\delta}p_{0,n}(f)^{1-\delta},\qquad \forall f\in\mathcal{D}(\overline{B}(x,1),F).
    \end{equation}

\end{proposition}
\begin{proof}
\(\Longrightarrow:\) There are $\delta \in (0,1)$ and \(N \geq 0,n\in\mathbb{N}\) such that, for all \(m\geq n\), there are \(K\geq 0\), \(k\geq m\), and \(C>0\) such that
\begin{equation}\label{DN in lemma}
\|f\|_{0,m}\leq Cp_{K,k}(f)^{\delta}p_{N,n}(f)^{1-\delta}, \qquad \forall f\in\mathcal{K}_w(F).
\end{equation}
Pick arbitrary \(m\geq n\) and choose \(K\geq M\), \(k\geq m\), and \(C>0\) such that \eqref{DN in lemma} holds.   There is $C >0$ such that, for all $x \in \partial F$, \(\alpha\in\mathbb{N}^d\) with \(\lvert \alpha\rvert\leq m\), and $f \in \mathcal{D}(\overline{B}(x,1),F)\subseteq \mathcal{K}_w(F)\),
\[
\lvert f^{(\alpha)}(x)\rvert \leq \|f\|_{0,m}\leq Cp_{K,k}(f)^{\delta}p_{N,n}(f)^{1-\delta}\leq Ce^{A_2(\delta K + (1-\delta) N)w(x)}p_{0,k}(f)^{\delta}p_{0,n}(f)^{1-\delta}.
\]
\(\Longleftarrow:\) Pick \(n\in\mathbb{N}\) and \(\delta\in (0,1)\) as in \eqref{local DN boundary}. Due to Theorem \ref{DN along boundary}, it suffices to show that, for all \(M\geq 0\) and \(m\geq n\), there are \(K\geq M\), \(k\geq m\), and \(C>0\) such that, for all \(x\in\partial F\) and  \(\alpha\in\mathbb{N}^d\) with \(\lvert \alpha\rvert\leq m\),
$$
e^{Mw(x)}\lvert f^{(\alpha)}(x)\rvert \leq Cp_{K,k}(f)^{\delta}p_{0,n}(f)^{1-\delta}, \qquad \forall f\in\mathcal{K}_w(F).
$$
Let \(m\geq n\) and \(M\geq 0\) be arbitrary and take \(k\geq m\) and \(K \geq 0\) such that \eqref{local DN boundary} holds. Choose  \(\varphi\in \mathcal{D}_{\overline{B}(0,1)}\) with \(\varphi = 1\) on \(\overline{B}(0,1/2)\) and set \(\varphi_x(y)=\varphi(y-x)\) for \(x\in \partial F\). Given $f \in \mathcal{K}_w(F)$, we consider $f\varphi_x \in \mathcal{D}(\overline{B}(x,1),F)$, where the product is meant in the sense of Whitney jets \cite[p.~133-134]{Frerick}.  By using Remark \ref{remark Whitney} in combination with Taylor's theorem and the Leibniz rule\footnote{Inequality \eqref{prodwhit} can also be shown directly, without using Remark \ref{remark Whitney}, via a rather long and tedious computation.}, we find that, for all $l \in \N$, there is $C >0$ such that, for all $x \in \partial F$,
\begin{equation}
\label{prodwhit}
p_{0,l}(f\varphi_x)\leq Cp_{\overline{B}(x,2)\cap F,l}(f\varphi_x)\leq Cp_{\overline{B}(x,2)\cap F,l}(f)\|\varphi\|_{\overline{B}(0,1),l}, \qquad \forall f \in \mathcal{K}_w(F),
\end{equation}
with 
$$
p_{\overline{B}(x,2)\cap F,l}(f) = \max\{\|f\|_{\overline{B}(x,2)\cap F,l},\max_{r\leq l}\lvert f\rvert_{\overline{B}(x,2)\cap F,r}\}.
$$
Hence, \eqref{local DN boundary} implies that, there is $C >0$ such that, for all $f \in \mathcal{K}_w(F)$,  \(x\in \partial F\), and \(\alpha\in\mathbb{N}^d\) with \(\lvert \alpha\rvert\leq m\),
\begin{align*}
    e^{Mw(x)}\lvert f^{(\alpha)}(x)\rvert &= e^{Mw(x)}\lvert (f\varphi_x)^{(\alpha)}(x)\rvert \leq Ce^{(M+K)w(x)}p_{0,k}(f\varphi_x)^{\delta}p_{0,n}(f\varphi_x)^{1-\delta} \\
    &\leq Ce^{(M+K)w(x)} p_{\overline{B}(x,2)\cap F,k}(f)^\delta p_{0,n}(f)^{1-\delta}  \\
    &\leq Cp_{ \frac{A_2(M+K)}{\delta},k}(f)^{\delta}p_{0,n}(f)^{1-\delta}.
\end{align*}
\end{proof}
\begin{theorem}\label{connection-2}
Let \(F\subsetneq \mathbb{R}^d\) be closed and let $w_1$ and $w_2$ be two weight functions with \(w_1\preccurlyeq w_2\). 
If  \(\mathcal{K}_{w_1}(F)\) has the extension property, then so has \(\mathcal{K}_{w_2}(F)\).
\end{theorem}
\begin{proof}
This follows by combining Theorem \ref{Whitney (DN)} with Proposition \ref{lemma local DN}.
\end{proof}
 \begin{remark}
 Assume that  \(w_1\not \preccurlyeq w_2\). 
 In Section \ref{sect-examples}, we shall see examples of closed sets $F \subsetneq \R^d$ such that \(\mathcal{K}_{w_1}(F)\) has the extension property, but \(\mathcal{K}_{w_2}(F)\) does not.     
 \end{remark}
\section{Sufficient and necessary geometric conditions for the extension property}\label{section 5}
In this section, we give various sufficient geometric conditions on a closed \(F\subsetneq \mathbb{R}^d\) in terms of $w$ which guarantee that \(\mathcal{K}_w(F)\) has the extension property.  We also present a necessary condition. All these conditions express  in some way that $F$ should be thick enough at infinity with respect to $w$.

 Given \(\alpha \in (0,1]\) and $\delta, S>0$, we define the \emph{parabolic cone}\footnote{For \(y\in\mathbb{R}\), we use the convention that \(y^{\prime}=0\) and \(y_d=y\). If \(d=1\), we thus see that \(\Delta_{\alpha}(\delta,S)=[-\delta,0]\) for all \(\alpha\in(0,1]\) and \(\delta,S>0\).} 
\[
\Delta_{\alpha}(\delta,S) := \{y = (y^{\prime},y_d)\in \mathbb{R}^{d} \mid  -\delta \leq y_d\leq -S\lvert y'\rvert^{\alpha}\}.
\] 
We write $\Delta_{\alpha} = \Delta_{\alpha}(1,1)$. Let $F \subsetneq \R^d$ be closed. A function \(\Phi\colon F\rightarrow \mathbb{R}^d\) is called a  \emph{\(C^{\infty}\)-diffeomorphism on F} if \(\Phi\) is bijective onto its image and if \(\Phi: F \to \Phi(F)\) and \(\Phi^{-1}: \Phi(F) \to F\) extend to a \(C^{\infty}\)--function on an open neighborhood of \(F\) and \(\Phi(F)\), respectively. We denote by \(\operatorname{O}(d)\) the orthogonal group on \(\mathbb{R}^d\).
 
We start with a general sufficient condition, from which all the others will readily follow. Broadly speaking, it says that \(\mathcal{K}_w(F)\) has the extension property if there is \(\alpha\in(0,1]\) such that, for every \(x\in\partial F\) and every neighborhood \(U\) of \(x\) in $\R^d$, there exists a subset of \(F\) that is \(C^{\infty}\)-diffeomorphic to \(\Delta_{\alpha}\), has nonempty intersection with \(U\), is sufficiently big with respect to \(U\), and  does not become too small for \(x\) approaching infinity with respect to $w$. 

\begin{theorem}\label{master theorem}
    Let \(F\subsetneq \mathbb{R}^d\) be closed. Assume there exist \(r >0\), \(\alpha \in (0,1]\),  a family  
    $
    (\Phi_{x,\varepsilon})_{x\in\partial F, \varepsilon\in(0,1]}
    $ of \(C^{\infty}\)-diffeomorphisms \(\Phi_{x,\varepsilon}\colon \Delta_{\alpha}\rightarrow \R^d\) with $\Phi_{x,\varepsilon}(\Delta_{\alpha}) \subseteq F$,
and a family $(y_{x,\varepsilon})_{x\in\partial F,\varepsilon\in(0,1]}$ of points in $\R^d$ with \(y_{x,\varepsilon}\in \overline{B}(x,\varepsilon)\cap \Phi_{x,\varepsilon}(\Delta_{\alpha})\) satisfying the following property: For all $\beta \in \N^d \backslash \{0\}$, there are $C,Q >0$ such that, for all \(\varepsilon\in(0,1]\),
  \begin{equation}\label{bounds big cone}
\max \{\sup_{z\in \Delta_{\alpha}} \lvert \partial^\beta \Phi_{x,\varepsilon}(z)\rvert,\lvert \partial^\beta \Phi_{x,\varepsilon}^{-1}(y_{x,\varepsilon})\rvert\}\leq Ce^{Qw(x)}\varepsilon^{-r|\beta|}, \qquad \forall x \in \partial F.
    \end{equation}
    Then, \(\mathcal{K}_w(F)\) has the extension property.
\end{theorem}
\begin{proof}  
We start by showing that we can always assume that  \(\Phi_{x,\varepsilon}(\Delta_{\alpha})\subseteq \overline{B}(x,2)\) 
 for all \(x\in \partial F\) and \(\varepsilon\in (0,1]\). To this end, we first prove that we may assume that \(\Phi_{x,\varepsilon}(0)=y_{x,\varepsilon}\).  Note that there are  \(\delta,S>0\) such that, 
for all $z \in \Delta_\alpha$, there is   \(R_z\in \operatorname{O}(d)\) with \( z + R_z(\Delta_{\alpha}(\delta,S)) \subseteq \Delta_{\alpha}\).  Write \(z_{x,\varepsilon}=\Phi_{x,\varepsilon}^{-1}(y_{x,\varepsilon})\in \Delta_{\alpha}\) and define \(L_{x,\varepsilon}(z)=z_{x,\varepsilon} + R_{z_{x,\varepsilon}}((\frac{\delta}{S})^{\frac{1}{\alpha}}z^{\prime},\delta z_d) \) for \(z=(z^{\prime},z_d)\in \Delta_{\alpha}\). Now set \(\tilde{\Phi}_{x,\varepsilon}=\Phi_{x,\varepsilon}\circ L_{x,\varepsilon}\). Then,  \(\tilde{\Phi}_{x,\varepsilon}\colon \Delta_{\alpha}\rightarrow \R^d\) is a  \(C^{\infty}\)-diffeomorphism with $\tilde{\Phi}_{x,\varepsilon}(\Delta_{\alpha}) \subseteq F$ and  \(\tilde{\Phi}_{x,\varepsilon}(0)=y_{x,\varepsilon}\) that satisfies \eqref{bounds big cone}, possibly with a bigger constant \(C\). 

Suppose that  \(\Phi_{x,\varepsilon}(0)=y_{x,\varepsilon}\).  Let $C, Q >0$ be  such that \eqref{bounds big cone} is valid for all \(\beta\in\mathbb{N}^d\) with \(\lvert\beta\rvert=1\). We may assume that $C \geq 1$. By applying the mean value theorem twice, we find that, for all  \(z=(z^{\prime},z_d)\in\Delta_{\alpha}\),
\begin{align}
\label{afschatting}
\lvert y_{x,\varepsilon}-\Phi_{x,\varepsilon}(z)\rvert &\leq |\Phi_{x,\varepsilon}(0) - \Phi_{x,\varepsilon}(0,z_d)| + |\Phi_{x,\varepsilon}(0,z_d) - \Phi_{x,\varepsilon}(z)| \\ \nonumber
&\leq \sqrt{d} \lvert z\rvert \sup_{t\in \Delta_{\alpha},1\leq j\leq d}\lvert \partial_j \Phi_{x,\varepsilon}(t)\rvert \leq \sqrt{d}Ce^{Qw(x)}\varepsilon^{-r}\lvert z\rvert.
\end{align}
Define
\[
T_{x,\varepsilon}\colon \Delta_{\alpha}\rightarrow \Delta_{\alpha}\colon (z^{\prime},z_d)\mapsto \left(\frac{\varepsilon^{\frac{r}{\alpha}}z^{\prime}}{(\sqrt{2d}Ce^{Qw(x)})^{\frac{1}{\alpha}}},\frac{\varepsilon^r z_d}{\sqrt{2d}Ce^{Qw(x)}}\right)
\]
Now set \(\tilde{\Phi}_{x,\varepsilon}=\Phi_{x,\varepsilon}\circ T_{x,\varepsilon}\). Then,  \(\tilde{\Phi}_{x,\varepsilon}\colon \Delta_{\alpha}\rightarrow \R^d\) is a  \(C^{\infty}\)-diffeomorphism with $\tilde{\Phi}_{x,\varepsilon}(\Delta_{\alpha}) \subseteq F$ and  \(\tilde{\Phi}_{x,\varepsilon}(0)=y_{x,\varepsilon}\) that satisfies \eqref{bounds big cone}, possibly with bigger constants $C$, $Q$, and $r$. Moreover, by \(T_{x,\varepsilon}(\Delta_{\alpha})\subseteq \overline{B}(0,e^{-Qw(x)}\varepsilon^r/(\sqrt{d}C))\) and \eqref{afschatting}, we get that \(\tilde{\Phi}_{x,\varepsilon}(\Delta_{\alpha})\subseteq \overline{B}(y_{x,\varepsilon},1) \subseteq \overline{B}(x,2)\).

From now on, we assume that \(\Phi_{x,\varepsilon}(\Delta_{\alpha})\subseteq \overline{B}(x,2)\) 
 for all \(x\in \partial F\) and  \(\varepsilon\in (0,1]\).
We continue by showing that there is $q \in \N^+$  such that, for all $M \geq 0$ and $m \in \N$, there are $K \geq M$ and $C >0$ such that, for all $\varepsilon \in (0,1]$,
    \begin{equation}\label{generalized Gorny}
    \sup_{x \in \partial F, |\beta| \leq m }e^{Mw(x)}\lvert f^{(\beta)}(y_{x,\varepsilon})\rvert\leq C\varepsilon^{-qm}\|f\|_{K,qm}^{\frac{1}{2}}\|f\|_{0,0}^{\frac{1}{2}}, \qquad \forall f\in \mathcal{K}_w(F).
    \end{equation}
 
 By Theorem \cite[Satz 4.3]{Tidten}, there is $s \in \N^+$ (independent of $m$) and  $C >0$ such that
    \begin{equation}\label{generalized Gorny-0}
    \|g\|_{\Delta_{\alpha},m}\leq C\|g\|_{\Delta_{\alpha},sm}^{\frac{1}{2}}\|g\|_{\Delta_{\alpha},0}^{\frac{1}{2}}, \qquad \forall g\in\mathcal{E}(\Delta_{\alpha}).
\end{equation}
By using Theorem \ref{Whitney extension theorem}, condition \eqref{bounds big cone}, and Faà di Bruno's formula, we find that there are $K \geq M$ and $C >0$ such that, for all $f \in  \mathcal{K}_w(F)$, $x \in \partial F$, $\beta \in \N^d$ with $|\beta| \leq m$, and $\varepsilon \in (0,1]$, (in the following, $K$ varies from line to line but only depends on $M$ and $m$) 
    \begin{align*}
    &e^{Mw(x)}\lvert f^{(\beta)}(y_{x,\varepsilon})\rvert=e^{Mw(x)}\lvert (f \circ \Phi_{x,\varepsilon} \circ \Phi_{x,\varepsilon}^{-1})^{(\beta)}(y_{x,\varepsilon})\rvert \\
    &\leq Ce^{Kw(x)} \varepsilon^{-rm}\|f \circ \Phi_{x,\varepsilon} \|_{\Delta_{\alpha},m} \\
    &\leq Ce^{Kw(x)}\varepsilon^{-rm}\|f\circ \Phi_{x,\varepsilon}\|_{\Delta_{\alpha},sm}^{\frac{1}{2}}\|f\circ \Phi_{x,\varepsilon}\|_{\Delta_{\alpha},0}^{\frac{1}{2}}\\
    &\leq Ce^{Kw(x)}\varepsilon^{-(r+\frac{s}{2})m}\|f\|_{F \cap \overline{B}(x,2), sm}^{\frac{1}{2}}\|f\|_{F \cap \overline{B}(x,2),0}^{\frac{1}{2}}\\
    &\leq  C\varepsilon^{-(r+\frac{s}{2})m} \|f\|_{2A_2K,sm}^{\frac{1}{2}}\|f\|_{0,0}^{\frac{1}{2}},
    \end{align*}
  This implies \eqref{generalized Gorny} with $q = \lceil r+\frac{s}{2} \rceil$.  We are ready to show that \(\mathcal{K}_w(F)\) has the extension property.
By Theorem \ref{DN along boundary}, it suffices to show that there is \(\delta\in (0,1)\) such that, for all $M \geq 0$ and $m \in \N$, there are \(K\geq M\), \(k\geq m\), and \(C>0\) such that
    \begin{equation}\label{DN master theorem}
   \sup_{x \in \partial F, |\beta| \leq m } e^{Mw(x)}\lvert f^{(\beta)}(x)\rvert \leq Cp_{K,k}(f)^\delta \|f\|_{0,0}^{1-\delta},\qquad \forall f\in \mathcal{K}_w(F).
    \end{equation}
    Let \(M\geq 0,m\in\mathbb{N}\) be arbitrary. Pick \(q\in\mathbb{N}^+\)   as in \eqref{generalized Gorny} and $K$ as in \eqref{generalized Gorny} with respect to $M$ and $2m$. We find that there is $C >0$ such that, for all $x \in \partial F$, $\beta \in \N^d$ with $|\beta| \leq m$, and $\varepsilon \in (0,1]$,
     \begin{align*}
    e^{Mw(x)}\lvert f^{(\beta)}(x)\rvert &\leq e^{Mw(x)}\lvert \partial^\beta T_{y_{x,\varepsilon}}^{2m} (f)(x)\rvert + e^{Mw(x)}\lvert R_{y_{x,\varepsilon}}^{2m} (f)^{(\beta)}(x)\rvert \\
    &\leq Ce^{Mw(x)}\max_{\lvert \gamma \rvert\leq 2m}\lvert f^{(\gamma)}(y_{x,\varepsilon})\rvert + C\varepsilon^{m}|f|_{M,2m} \\
    &\leq C \varepsilon^{-2qm}\|f\|_{K,2qm}^{\frac{1}{2}}\|f\|_{0,0}^{\frac{1}{2}} +C\varepsilon^{m}|f|_{K,2qm}.
    \end{align*}
    Since $2 \sqrt{ab} \leq \rho a + \rho^{-1} b$ for all $a,b \geq 0$ and $\rho >0$, we find that there is $C >0$ such that
\begin{align*}
     e^{Mw(x)}\lvert f^{(\beta)}(x)\rvert &\leq  C \varepsilon^{-2qm}( \varepsilon^{(2q+1)m} \|f\|_{K,2qm} +  \varepsilon^{-(2q+1)m}\|f\|_{0,0}) +C\varepsilon^{m}|f|_{K,2qm} \\
     & \leq C(\varepsilon^m p_{K,2qm}(f) + \varepsilon^{-(4q +1)m}\|f\|_{0,0}).
    \end{align*}
  Minimizing over \(\varepsilon\in (0,1]\) and using that $p_{K,2qm}(f) \geq \| f\|_{0,0}$, we obtain that there is $C >0$ such that
  $$
    e^{Mw(x)}\lvert f^{(\beta)}(x)\rvert \leq  C p_{K, 2qm}(f)^\delta \|f\|_{0,0}^{1-\delta},
  $$
  with $\delta = \frac{4q+1}{4q+2}$ (which is independent of $m$ and $M$).
\end{proof}
\begin{remark}
    Let \(K\subseteq \mathbb{R}^d\) be compact, let \(s\in\mathbb{N}^+\), and let \(Q \subseteq \mathbb{R}^d\) be a cube with \(K\subseteq \operatorname{int}(Q)\). A continuous linear extension operator \(E\colon \mathcal{E}(K)\rightarrow \mathcal{D}_Q\) is called \emph{$s$-tame} if, for all \(m\in\mathbb{N}\), there is \(C>0\) with 
   \[\vertiii{E(f)}_{0,m}\leq Cp_{0,sm}(f), \qquad \forall \in\mathcal{E}(K). \]
 Assume that \(K\) admits an \(s\)--tame extension operator and that the topology on \(\mathcal{E}(K)\) is induced by the sup-norms \(\{\|\cdot\|_{n,K}\mid n\in\mathbb{N}\}\) (cf.\ Theorem \ref{lemma no Whitney norms}). Then, Theorem \ref{master theorem} remains valid upon replacing \(\Delta_{\alpha}\) with \(K\), if we add the assumption that  there is $R >0$ such that \(\Phi_{x,\varepsilon}(K)\subseteq \overline{B}(x,R)\) for all \(x\in\partial F,\varepsilon \in (0,1]\). The same proof as above applies, provided we can show a suitable version of inequality \eqref{generalized Gorny-0}. Let \(E\colon \mathcal{E}(K)\rightarrow \mathcal{D}_Q\) be an \(s\)--tame continuous linear extension operator. By the multivariate Gorny inequality from \cite[Example 3.13]{Frerick} applied to \(Q\), we obtain that there is $C >0$ such that
    \[
    \|f\|_{K,m}\leq \vertiii{E(f)}_{0,m}\leq C\vertiii{E(f)}_{0,2m}^{\frac{1}{2}}\vertiii{E(f)}_{0,0}^{\frac{1}{2}}\leq C\|f\|_{K,2sm}^{\frac{1}{2}}\|f\|_{K,0}^{\frac{1}{2}}, \qquad \forall f \in\mathcal{E}(K).
    \]    
    We refer to \cite{No loss of derivatives, Tame extension operators} for geometric characterizations of sets $K$ admitting $s$--tame continuous linear extension operators.
\end{remark}

Theorem \ref{master theorem} simplifies a lot if we can choose the $\Phi_{x,\varepsilon}$ in such a way that   \(x \in \Phi_{x,\varepsilon}(\Delta_{\alpha})\) for all $x \in \partial F$ and $\varepsilon \in (0,1]$; in such a case, we obtain a global version of Tidtens' cone condition \cite[Satz 4.6]{Tidten}.

\begin{corollary}\label{cone condition}
Let \(F\subsetneq \mathbb{R}^d\) be closed. Assume there exist  \(\alpha\in(0,1]\) and a family \((\Phi_x)_{x\in \partial F}\) of \(C^{\infty}\)-diffeomorphisms \(\Phi_x\colon \Delta_{\alpha}\rightarrow \mathbb{R}^d\) with \(x\in\Phi_x(\Delta_{\alpha})\subseteq F \) satisfying the following property: For all $\beta \in \N^d \backslash \{0\}$, there are $C,Q >0$, such that
\begin{equation}\label{estimate on diffeomorphisms}
\max\{\sup_{z\in\Delta_{\alpha}}\lvert \Phi_x^{(\beta)}(z)\rvert, \lvert (\Phi_x^{-1})^{(\beta)}(x)\rvert\}\leq Ce^{Qw(x)}, \qquad \forall x \in \partial F.
\end{equation}
    Then, \(\mathcal{K}_w(F)\) has the extension property.
\end{corollary}
\begin{proof}
This follows from Theorem \ref{master theorem}. 
\end{proof}
 Next, we give a geometrically transparent consequence of Theorem \ref{master theorem}, it generalizes a result of Frerick \cite[Theorem 3.15]{Frerick} as well as the extension result concerning the space $\mathcal{B}(\R^d)$ for sets with minimally smooth boundary, mentioned in the introduction  (see also Remark \ref{Steinrem} below).

\begin{theorem}\label{general Frerick}
Let \(F\subsetneq \mathbb{R}^d\) be closed. Assume there are $\alpha \in (0,1]$ and $C,Q,r >0$  such that, for all $x \in \partial F$ and $\varepsilon \in (0,1]$, there exist  \(y_{x,\varepsilon} \in \overline{B}(x,\varepsilon)\cap F\), $\delta_{x,\varepsilon}, S_{x,\varepsilon} > 0$, and $R_{x,\varepsilon} \in \operatorname{O}(d)$ 
with
$$
y_{x,\varepsilon} + R_{x,\varepsilon}\Delta_\alpha(\delta_{x,\varepsilon}, S_{x,\varepsilon}) \subseteq F
$$
and
$$
\delta_{x,\varepsilon} \geq C^{-1}e^{-Qw(x)} \varepsilon^r, \qquad S_{x,\varepsilon} \leq Ce^{Qw(x)} \varepsilon^{-r}.
$$
Then, \(\mathcal{K}_w(F)\) has the extension property.
\end{theorem}
\begin{proof}
We may assume that \(\delta_{x,\varepsilon}\leq 1, S_{x,\varepsilon}\geq 1\) for all \(x\in\partial F, \varepsilon\in (0,1]\). For  \(x\in\partial F\) and \(\varepsilon \in (0,1]\), we define
$$
\Phi_{x,\varepsilon}(z)= y_{x, \varepsilon}+  R_{x,\varepsilon} \left (  \left (\frac{\delta_{x,\varepsilon}z'}{S_{x,\varepsilon}}\right)^ {\frac{1}{\alpha}}, \delta_{x,\varepsilon} z_{d} \right), \qquad z=(z^\prime,z_d) \in \Delta_\alpha.
$$
Then, $(\Phi_{x,\varepsilon})_{x\in\partial F, \varepsilon\in(0,1]}$ and  $(y_{x,\varepsilon})_{x\in\partial F, \varepsilon\in(0,1]}$ satisfy the assumptions of Theorem \ref{master theorem}.
\end{proof}
Similarly as before, Theorem \ref{general Frerick} becomes much easier if we can choose $y_{x,\varepsilon} = x$ for all $x \in \partial F$ and $\varepsilon \in (0,1]$.
\begin{corollary}\label{cone condition-easy}
Let \(F\subsetneq \mathbb{R}^d\) be closed. Assume there are $\alpha \in [0,1]$ and $C,Q>0$  such that, for all $x \in \partial F$, there exist  $\delta_{x}, S_{x} > 0$, and $R_{x} \in \operatorname{O}(d)$ 
with
$$
x+ R_{x}\Delta_\alpha(\delta_{x}, S_{x}) \subseteq F
$$
and
$$
\delta_{x} \geq C^{-1}e^{-Qw(x)}, \qquad S_{x} \leq Ce^{Qw(x)}.
$$
Then, \(\mathcal{K}_w(F)\) has the extension property.
\end{corollary}
\begin{proof}
This follows from Theorem \ref{general Frerick}. 
\end{proof}

\begin{remark}\label{Steinrem}
For $w =0$, Corollary \ref{cone condition-easy} reads as follows: \emph{Let $F \subsetneq \R^d$ be closed. Assume there are  \(\alpha\in(0,1]\) and $\delta, S >0$  such that, for all $x \in \partial F$, there exist  $R_x \in \operatorname{O}(d)$ with
$$
x+ R_x \Delta_\alpha(\delta,S) \subseteq F.
$$
 Then, \(\mathcal{B}(F)\) has the extension property.}

In particular, setting \(\alpha = 1\), we obtain that \(\mathcal{B}(F)\) has the extension property if \(F\) has minimally smooth boundary \cite[Section 3.3]{Stein}. As mentioned in the introduction, this also follows from Stein's extension theorem for Sobolev spaces \cite[p.\ 181]{Stein}. However, our result enables us to treat sets that locally have \(\operatorname{Lip}^\alpha\)--boundary for some \(\alpha\in (0,1)\); consider e.g.\ the set \eqref{vbintro} with $a= b=0$ from the introduction. 

As another example,  we mention that Stein \cite[p.~189, Example 3]{Stein} showed that \(D=\bigcup_{i\in\mathbb{N}} I_i\), with \(\{I_i\}_{i\in\mathbb{N}}\) a family of disjoint closed intervals in \(\mathbb{R}\), has minimally smooth boundary if there is \(\delta >0\) such that \(d(I_i,I_j)\geq \delta\) for all \(i,j\in\mathbb{N}\) with \(i\not =j\) and the length of $I_j$ is at least \(\delta\). In particular, \(\mathcal{B}(D)\) has the extension property if this is the case. It follows from our result that \(\mathcal{B}(D)\) has the extension property even without the separation condition \(d(I_i,I_j)\geq \delta\) for all \(i,j\in\mathbb{N}\) with \(i\not =j\) (see also Theorem \ref{bound on length} below.) 

On the other hand, Stein explicitly constructs an extension operator that simultaneously extends all orders of differentiability (in the sense of Sobolev spaces).
\end{remark}

We now clarify how Corollary \ref{cone condition} implies Vladimirov's extension theorem for the Schwartz space of rapidly decreasing smooth functions \cite[p.~10] {Vladimirov}. We need to introduce some terminology.

Let \(\alpha \in (0,1]\). As customary,  a function \(\phi\colon A \subseteq \R^d \rightarrow \R\)  is called \(\operatorname{Lip}^{\alpha}\) on $A$ if there is $C >0$ such that
    \[
    \lvert \phi(x)-\phi(y)\rvert \leq C\lvert x-y\rvert^{\alpha}, \qquad \forall x,y\in A.
    \]
    We call $C$ a \emph{Lipschitz bound} of $\phi$. 
A closed set \(G\subseteq \mathbb{R}^d\) is called a \emph{special  \(\operatorname{Lip}^{\alpha}\)-domain}\footnote{We have chosen to define a special \(\operatorname{Lip}^{\alpha}\)-domain as a closed set in \(\mathbb{R}^d\). In \cite{Vladimirov}, the authors would refer to our notion of a special \(\operatorname{Lip}^{\alpha}\)-domain as the closure of a special \(\operatorname{Lip}^{\alpha}\)-domain.}   \emph{in $\R^d$} if there is  \(R\in\operatorname{O}(d)\) and a  \(\operatorname{Lip}^{\alpha}\)-function \(\phi\colon \mathbb{R}^{d-1}\rightarrow \R\) such that
\[
G=R(\{(y^{\prime},y_d)\in \mathbb{R}^{d} \mid y_d\leq \phi(y^{\prime})\}).
\]
Let  $F \subseteq \R^d$ be closed. We say  that $F$ is a \emph{ \(\operatorname{Lip}^{\alpha}\)-domain at $x \in \partial F$} if there are $\delta >0$ and a special  \(\operatorname{Lip}^{\alpha}\)-domain $G \subseteq \R^d$ such that \(F\cap \overline{B}(x,\delta)=G\cap \overline{B}(x,\delta)\). We call $F$ a \emph{\(\operatorname{Lip}^{\alpha}\)-domain in $\R^d$} if it is a \(\operatorname{Lip}^{\alpha}\)-domain at every $x \in \partial F$.

Let \(i: \mathbb{R}^d\setminus\{0\}\rightarrow \mathbb{R}^d\setminus \{0\}, \, x\mapsto x/\lvert x\rvert^2\) be the Kelvin inversion map at $0$. Set \(i(0)=\infty\) and \(i(\infty)=0\). An unbounded closed set $F \subseteq \R^d$  is called a \emph{\(\operatorname{Lip}^{\alpha}\)-domain in $\overline{\R}^d$} if it is a \(\operatorname{Lip}^{\alpha}\)-domain in $\R^d$ and \((i(F)\cup\{0\})\setminus\{\infty\}\) is a \(\operatorname{Lip}^{\alpha}\)-domain at \(0\).

\begin{proposition}\cite[p.~10] {Vladimirov}
 Assume that \(F\subsetneq \mathbb{R}^d\) is a \(\operatorname{Lip}^{\alpha}\)-domain in \(\overline{\mathbb{R}}^d\) for some \(\alpha\in (0,1]\). Then, $\mathcal{S}(F)$ has the extension property.
\end{proposition}
\begin{proof}
We use Corollary \ref{cone condition}.
There is \(\varepsilon\in (0,1]\) and a special \(\operatorname{Lip}^{\alpha}\)-domain \(G\subseteq \mathbb{R}^d\) such that \((i(F)\cup\{0\})\cap \overline{B}(0,\varepsilon)=G\cap \overline{B}(0,\varepsilon)\). Pick \(R\in \operatorname{O}(d)\) and a \(\operatorname{Lip}^{\alpha}\)--function \(\phi\colon \mathbb{R}^{d-1}\rightarrow \mathbb{R}\) with Lipschitz bound \(C\geq 1\) such that  \(G=R(\{(y^{\prime},y_d)\in \mathbb{R}^{d}\mid y_d\leq \phi(y^{\prime})\})\).
For  \(x\in \partial F\) with \(\lvert x\rvert >2/\varepsilon\), we define 
\[
T_x(y^{\prime},y_d) = i(x) + R\left(\left(\frac{y^{\prime}}{(2\sqrt{2}C\lvert x\rvert)^{\frac{1}{\alpha}}}, \frac{y_d}{2\sqrt{2}\lvert x\rvert}\right)\right), \qquad (y^{\prime},y_d)  \in \Delta_\alpha.
\]
Note that  \(T_x(\Delta_{\alpha})\subseteq \overline{B}(0,\varepsilon)\) and that \(0\not \in T_{x}(\Delta_{\alpha})\). Set \(\Phi_x=i \circ T_x\). Then, $\Phi_x$ is a $C^\infty$-diffeomorphism on $\Delta_\alpha$  and 
$\Phi_x(\Delta_\alpha) \subseteq F$ (as $\phi$ has Lipschitz bound $C$). Moreover, for all $m \in \N$,  there are $C, Q >0$ such that, for all  \(x\in \partial F\) with \(\lvert x\rvert >2/\varepsilon\),
$$
 \max\{\|\Phi_x\|_{\Delta_{\alpha},m},\|\Phi_x^{-1}\|_{\Phi_x(\Delta_{\alpha}),m}\}\leq C(1+\lvert x\rvert)^Q.
$$
There are \(\delta, S>0\) such that, for all \(x\in\partial F\) with \(\lvert x\rvert\leq 2/\varepsilon\), there is \(R_x\in\operatorname{O}(d)\) such that \(x+R_x(\Delta_{\alpha}(\delta,S))\subseteq F\). For \(x\in\partial F\) with \(\lvert x\rvert\leq 2/\varepsilon\), we hence define \(\Phi_x(y)=x+R_x((\frac{\delta}{S})^{\frac{1}{\alpha}}y^{\prime},y_d)\), \(y=(y^{\prime},y_d)\in\Delta_{\alpha}\). 
Then, $(\Phi_{x})_{x\in\partial F}$ satisfies the assumptions of Corollary \ref{cone condition}.
 \end{proof}
\begin{remark}
Theorem \ref{general Frerick} and Corollary \ref{cone condition-easy} provide natural examples of closed sets $F \subsetneq \R^d$ for which $\mathcal{S}(F)$ has the extension property although $F$ is not a \(\operatorname{Lip}^{\alpha}\)-domain in $\overline{\R^d}$ for any $\alpha \in (0,1]$; consider e.g.\ the sets \eqref{vbintro} with $a= 0,b>0$ from the introduction. These type of sets will be studied in more detail in the next section. 
\end{remark}

We end this section by proving a necessary condition for $\mathcal{K}_w(F)$ to
have the extension property.

\begin{theorem}\label{hyperplane theorem}
Let \(F\subsetneq \mathbb{R}^d\) be closed.   If \(\mathcal{K}_w(F)\) has the strong extension property, there are \(c,Q,r >0 \) such that for, all $x \in F$, all affine hyperplanes $H \subseteq \R^d$ containing $x$,
and all $\varepsilon \in (0,1]$,
    \begin{equation}\label{hyperlane bound}
        \sup_{y \in F\cap\overline{B}(x,\varepsilon)}d(y,H)\geq ce^{-Qw(x)}\varepsilon^r.    \end{equation}
\end{theorem}
\begin{proof}
Theorem \ref{Whitney (DN)} implies that there are \(\delta \in (0,1)\), \(N\geq 0,n\in\mathbb{N},K\geq 0,k\geq n+1\), and \(C>0\) such that 
\begin{equation}\label{necessity DN}
\|f\|_{0,n+1}\leq Cp_{N,n}^{\delta}(f)p_{K,k}^{1-\delta}(f), \qquad \forall f\in\mathcal{K}_w(F).
\end{equation}
Take an arbitrary \(x\in F\) and an affine hyperplane \(H\subseteq \mathbb{R}^d\) that contains \(x\). Choose a unit vector \(v\in\mathbb{R}^d\) such that \(H=\{z\in\mathbb{R}^d\mid v\cdot z=v\cdot x\}\).
Let  \(\varphi\in \mathcal{D}_{\overline{B}(0,1/2)}\) be such that \(\varphi\equiv 1\) on \(\overline{B}(0,1/4)\). For $\varepsilon \in (0,1]$, we define
$f_\varepsilon(z)=\varphi((z-x)/\varepsilon)(v\cdot z-v\cdot x)^{n+1}$, $z \in \mathbb{R}^{d}$.
 Note that $f_\varepsilon \in  \mathcal{D}_{\overline{B}(x,\varepsilon/2)}$.  In particular, we may view $f_{\varepsilon}$ as an element of $\mathcal{K}_w(F)$. We now estimate both sides of \eqref{necessity DN} for $f = f_\varepsilon$.  We get that, for all $\varepsilon \in (0,1]$,
 $$
\| f_\varepsilon\|_{0,n+1} \geq \frac{1}{d^{(n+1)/2}} \left\lvert \frac{\partial^{n+1}f_{\varepsilon}}{\partial v^{n+1}}(x)\right\rvert= \frac{(n+1)!}{d^{(n+1)/2}}
 $$
 where \(\displaystyle\frac{\partial}{\partial v}\) denotes the directional derivative in the direction \(v\). 
 For the right-hand side, we treat the sup - and Whitney norms separately. There is $C >0$ such that, for all $\varepsilon \in (0,1]$, 
$$
\|f_{\varepsilon}\|_{N,n}= \sup_{z \in F \cap \overline{B}(x,\varepsilon/2),\lvert \alpha\rvert\leq n} e^{Nw(z)} | \partial^\alpha f_\varepsilon(z)| \leq Ce^{A_1Nw(x)} \sup_{y \in F\cap\overline{B}(x,\varepsilon/2)}|v\cdot y-v\cdot x|
$$
and 
$$
\|f_{\varepsilon}\|_{K,k}\leq Ce^{A_1Kw(x)} \varepsilon^{-(k-n-1)}.
$$
Note that, for all $z,\tilde{z} \in  F\cap\overline{B}(x,\varepsilon)$  and $\xi \in [z,\tilde{z}]$, it holds that \(\lvert v\cdot \xi-v\cdot x\rvert\leq \max\{\lvert v\cdot z-v\cdot x\rvert,\lvert v\cdot \tilde{z}-v\cdot x\rvert\}\leq \sup_{y\in F\cap \overline{B}(x,\varepsilon)}\lvert v\cdot y-v\cdot x\rvert\). 
Hence, Taylor's theorems gives that there is $C >0$ such that, for all $\varepsilon \in (0,1]$, 
\begin{align*}
\max_{l\leq n}|f_{\varepsilon}|_{N,l}&\leq \max_{l\leq n}\{\lvert f_{\varepsilon}\rvert_{N,l,\frac{\varepsilon}{2}},Ce^{A_1Nw(x)}\sup_{y\in F\cap \overline{B}(x,\frac{\varepsilon}{2})}\lvert v\cdot y-v\cdot x\rvert \}\\
&\leq Ce^{A_1Nw(x)}\max_{l\leq n}\{\lvert f_{\varepsilon}\rvert_{\overline{B}(x,\varepsilon),l},\sup_{y\in F\cap \overline{B}(x,\frac{\varepsilon}{2})}\lvert v\cdot y-v\cdot x\rvert\}\\
&\leq Ce^{A_1Nw(x)}\sup_{y \in F\cap\overline{B}(x,\varepsilon)}|v\cdot y-v\cdot x|
\end{align*}
and 
\[
\max_{l\leq k}|f_{\varepsilon}|_{K,l}\leq Ce^{A_1Kw(x)} \varepsilon^{-(k-n-1)}.
\]
The claim now follows by plugging in these estimates in \eqref{necessity DN} and by noting that \(d(y,H)=\lvert v\cdot y-v\cdot x\rvert\) for all \(y\in\mathbb{R}^d\).
\end{proof}
\section{Examples}\label{sect-examples}
In this final section, we discuss the extension property  for two concrete classes of sets, namely,  regions under the graph of a function and disjoint unions of cubes. In both cases, under mild assumptions, we will be able to give a complete characterization of the extension property in terms of a thickness condition at infinity with respect to $w$. As a consequence, given two weight functions $w_1$ and $w_2$ with \(w_1\not\preccurlyeq w_2\), 
we will construct a closed set $F \subsetneq \R^d$ such that $\mathcal{K}_{w_1}(F)$ has the extension property, but   $\mathcal{K}_{w_2}(F)$ does not.

Recall from Definition \ref{defphi} that, given a continuous function \(\phi\colon \mathbb{R}^d\rightarrow [0,\infty)\), we write
    \[
    F_{\phi} = \{(x,x_{d+1})\in \R^{d+1}\mid 0\leq x_{d+1}\leq \phi(x)\}.
    \]
If for every $x \in \R^d$ there is $\varepsilon>0$ and $\alpha \in (0,1]$ such that $\phi$ is $\operatorname{Lip}^\alpha$ on $\overline{B}(x,\varepsilon)$, then $\mathcal{E}(F_\phi)$ has the extension property (see e.g.\  \cite[Theorem II]{Bierstone}). Our goal is to study the extension property for  $\mathcal{K}_w(F_{\phi})$ in terms of the behavior of $\phi(x)$ as $|x| \to \infty$. We start with a necessary condition.

\begin{proposition}\label{necessity multivariate case}
Let \(\phi\colon \mathbb{R}^d\rightarrow [0,\infty)\) be continuous. 
If \(\mathcal{K}_w(F_{\phi})\) has the extension property, there  are $c,Q,r >0$ such that, for all $\varepsilon \in (0,1]$,
\begin{equation}\label{thickness necessity: first condition}
\sup_{y\in \overline{B}(x,\varepsilon)}\phi(y)\geq ce^{-Qw(x,0)}\varepsilon^r, \qquad \forall x \in \R^d.
    \end{equation}
\end{proposition}
\begin{proof}
    Since \((x,0)\in F_{\phi}\) for all \(x\in\mathbb{R}^{d}\), we obtain from Theorem \ref{hyperplane theorem} with \(H = \{(z,z_{d+1})\in\mathbb{R}^{d+1}\mid z_{d+1}=0\}\) that there are \(c,Q,r >0\) such that, for all $x \in \R^d$ and $\varepsilon \in (0,1]$,
 \[\sup_{y\in\overline B(x,\varepsilon)} \phi(y) \geq \sup_{\tilde{y}\in F_\phi \cap \overline{B}((x,0),\varepsilon)}d(\tilde{y},H)\geq ce^{-Qw(x,0)}\varepsilon^r.\]
\end{proof}

Next, we show that \eqref{thickness necessity: first condition} is also sufficient for $\mathcal{K}_w(F_\phi)$ to have the extension property if $\phi$ satisfies a certain regularity condition, which says that the set $F_\phi$ does not become too cuspidal in the direction of the $x_{d+1}$-axis as $|x| \to \infty$ with respect to $w$; we already used this condition in Example \ref{cuspidalnot}. 
\begin{theorem}\label{sufficiency multivariate case: new version}
Let \(\phi\colon \mathbb{R}^d\rightarrow [0,\infty)\). Assume that there are $\alpha \in (0,1]$ and $C,L >0$  such that
\begin{equation}
\label{changingLipbound}
   \lvert \phi(x)-\phi(y)\rvert \leq  Ce^{Lw(x,\phi(x))}\lvert x-y\rvert^{\alpha}, \qquad \forall x,y\in \R^d.
 \end{equation}
Then, \(\mathcal{K}_w(F_{\phi})\) has the extension property if and only if there are $c,Q,r >0$ such that  \eqref{thickness necessity: first condition} holds for all $x \in \R^d$ and $\varepsilon \in (0,1]$.
\end{theorem}
\begin{proof}
Proposition \ref{necessity multivariate case} yields that the condition \eqref{thickness necessity: first condition} is necessary. We now show that it is also sufficient.
By Theorem \ref{general Frerick}, it is enough to show that there are $C,Q,r >0$  such that, for all $\tilde{x} \in \partial F_\phi$ and $\varepsilon \in (0,1]$, there exist  \(\tilde{y}_{\tilde{x},\varepsilon} \in \overline{B}(\tilde{x},\varepsilon)\cap F\) and  $\delta_{\tilde{x},\varepsilon}, S_{\tilde{x},\varepsilon} > 0$
with
$$
y_{\tilde{x},\varepsilon} + \Delta_\alpha(\delta_{\tilde{x},\varepsilon}, S_{\tilde{x},\varepsilon}) \subseteq F_\phi, \qquad \delta_{\tilde{x},\varepsilon} \geq C^{-1}e^{-Qw(\tilde{x})} \varepsilon^r, \qquad S_{\tilde{x},\varepsilon} \leq Ce^{Qw(\tilde{x})}\varepsilon^{-r}.
$$
We start by showing this for points $\tilde {x} \in \partial F_\phi$ of the form $(x,\phi(x))$, $x \in \R^d$. 
Let  \(\varepsilon\in (0,1]\) be arbitrary and choose \(C,L>0\) as in  \eqref{changingLipbound}. For $\tilde{x} = (x,\phi(x))$ with $\phi(x) \geq 1$, we can take $y_{\tilde{x},\varepsilon} = \tilde{x}$,  $\delta_{\tilde{x},\varepsilon} =1$, and $S_{\tilde{x}, \varepsilon} =  Ce^{Lw(x,\phi(x))}$. We now consider the case $\tilde{x} = (x,\phi(x))$ with $\phi(x) < 1$. We may assume that \(C\geq 1\). Set  $\rho_{x,\varepsilon} = ( \varepsilon (\sqrt{2}C)^{-1} e^{-Lw(\tilde{x})})^{\frac{1}{\alpha}}$. Then, $(y,\phi(y)) \in \overline{B}(\tilde{x}, \varepsilon)$ for all $y \in \overline{B}(x,\rho_{x,\varepsilon})$. Condition \eqref{thickness necessity: first condition} yields that there are $c',Q >0$ and $y_{x,\varepsilon} \in \overline{B}(x,\rho_{x,\varepsilon})$ with $\phi(y_{x,\varepsilon}) \geq c'e^{-A_1Qw(\tilde{x})}\rho_{x,\varepsilon}^r$. There is $D >0$ such that
\[ \lvert \phi(y_{x,\varepsilon})-\phi(y)\rvert \leq De^{A_1Lw(\tilde{x})}\lvert y_{x,\varepsilon}-y\rvert^{\alpha}, \qquad \forall y \in \R^d. \]
Hence, we can take $y_{\tilde{x},\varepsilon} = (y_{x,\varepsilon},\phi(y_{x,\varepsilon}))$,  $\delta_{\tilde{x},\varepsilon} =\phi(y_{x,\varepsilon})$, and $S_{\tilde{x}, \varepsilon} =  De^{A_1Lw(\tilde{x})}$. Next, we treat the points \(\tilde{x}=(x,0)\), \(x\in\mathbb{R}^d\). If \(\min_{y\in\overline{B}(x,\varepsilon/(2\sqrt{2}))} \phi(y)>\varepsilon/(2\sqrt{2})\), we can take \(y_{\tilde{x},\varepsilon}=(x,\varepsilon/(2\sqrt{2})),\delta_{\tilde{x},\varepsilon}=\varepsilon/(2\sqrt{2})\), and \(S_{\tilde{x},\varepsilon}=1\). The case \(\min_{y\in\overline{B}(x,\varepsilon/(2\sqrt{2}))}\phi(y)<\varepsilon/(2\sqrt{2})\) follows via a similar reasoning as the case \(\tilde{x}=(x,\phi(x)) \) with \(\phi(x) <  1\). 

\end{proof}
If $\phi$ is radial and non-increasing, i.e., $\phi(x) = \tau(|x|)$, $x \in \R^d$, for some non-increasing $\tau: \R \to [0,\infty)$, and \(\operatorname{Lip}^{\alpha}\) in a neighborhood around the origin for some $\alpha \in (0,1]$, we can drop the assumption \eqref{changingLipbound} in Theorem \ref{sufficiency multivariate case: new version} and condition \ref{thickness necessity: first condition} becomes much easier. 
\begin{theorem}\label{sufficiency multivariate case: new version-2}
Let \(\phi\colon \mathbb{R}^d\rightarrow [0,\infty)\) be continuous, radial, non-increasing, and \(\operatorname{Lip}^{\alpha}\) on $\overline{B}(0,\varepsilon)$ for some $\alpha \in (0,1]$ and $\varepsilon >0$. Then,  \(\mathcal{K}_w(F_{\phi})\) has the extension property if and only if there are $c,Q>0$ such that 
\begin{equation}\label{new-cond}
\phi(x)\geq ce^{-Qw(x,0)}, \qquad \forall x\in\mathbb{R}^d.
\end{equation}
\end{theorem}
\begin{proof}
Suppose first that  \(\mathcal{K}_w(F_{\phi})\) has the extension property. By Proposition \ref{necessity multivariate case}, condition  \eqref{thickness necessity: first condition} holds. For \(x\in\mathbb{R}^d \backslash \{0\}\), we set $y_x = \frac{x}{|x|}(|x|+1)$. Then, $|x-y_x| = 1$. As $\phi$ is radially non-increasing, \eqref{thickness necessity: first condition} with \(\varepsilon=1\) implies that there is $c>0$ such that
$$
\phi(x) = \sup_{z\in \overline{B}(y_x,1)} \phi(z) \geq ce^{-Qw(y_x,0)} \geq ce^{-A_1Qw(x,0)}. 
$$
To show the sufficiency of \eqref{new-cond}, we use  Corollary \ref{cone condition-easy}. We only give the proof for points \(\tilde{x}\in\partial F_{\phi}\) of the form \((x,\phi(x))\), \(x\in\mathbb{R}^d\); points of the form \((x,0)\), \(x\in\mathbb{R}^d\), can be treated in a similar way. We first consider the case \(\tilde{x}=(x,\phi(x))\) with \(\lvert x\rvert \leq \varepsilon\). Since \(\phi\) is \(\operatorname{Lip}^{\alpha}\) on \(\overline{B}(0,\varepsilon)\), there are \(\delta,S>0\) such that \(\tilde{x}+\Delta_{\alpha}(\delta,S)\subseteq F_{\phi}\). For \(\tilde{x}=(x,\phi(x))\) with \(\lvert x\rvert >\varepsilon\), we set \(z_x= \frac{x}{\lvert x\rvert}(\lvert x\rvert-\frac{\min\{\lvert x\rvert,\phi(x)\}}{2})\) and define \[C_{x}=\overline{B}\left(z_x,\frac{\min\{\lvert x\rvert,\phi(x)\}}{2}\right)\times[0,\min\{\lvert x\rvert,\phi(x)\}].\] 
Note there are \(\delta,S>0\) and \(R\in\operatorname{O}(d)\) such that, for all \(x\in\mathbb{R}^d\) with \(\lvert x\rvert > \varepsilon\), \[\tilde{x}+R\Delta_{\alpha}(\min\{\lvert x\rvert,\phi(x)\}\delta,S)\subseteq C_x\subseteq F_{\phi}.\] Since \(\phi\) is bounded, condition \eqref{new-cond} gives that there are \(c,M>0\) such that \(\min\{\lvert x\rvert,\phi(x)\}\geq ce^{-Mw(\tilde{x})}\) for all \(x\in\mathbb{R}^d\) with \(\lvert x\rvert>\varepsilon\). Corollary \ref{cone condition-easy}  implies the result.
\end{proof}
\begin{remark}
    Let \(\phi\colon\mathbb{R}^d\rightarrow [0,\infty)\) be radial, non-decreasing, and \(\operatorname{Lip}^{\alpha}\) on \(\overline{B}(0,\varepsilon)\) for some \(\alpha\in(0,1]\) and \(\varepsilon>0\). Then, \(\mathcal{K}_w(F_{\phi})\) has the extension property. This can be shown by using a similar reasoning as in Theorem \ref{sufficiency multivariate case: new version-2}.
\end{remark}
\begin{example}\label{example multivariate case} As in the introduction, we consider the sets
$$
F_{a,b} = \{(x,x_{d+1})\in \R^{d+1}\mid 0\leq x_{d+1}\leq e^{-|x|^a}(1+|x|)^{-b}\},
$$
and
$$
F^\alpha _{a,b} = \{(x,x_{d+1})\in \R^{d+1}\mid 0\leq x_{d+1}\leq e^{-|x|^a}(1+|x|)^{-b}(1-\cos(|x|))^\alpha\},
$$
where $a,b \geq 0$ and $\alpha \in (0,1]$. Then, Theorem \ref{sufficiency multivariate case: new version-2} implies that (see Example \ref{example weighted spaces} for the used jet spaces)
\begin{itemize}
    \item \(\mathcal{B}(F_{a,b})\)  has the extension property if and only if \(a= b =0\).
    \item \(\mathcal{S}(F_{a,b})\) has the extension property if and only if \(a=0\).
    \item Let \(p >0\). \(\mathcal{K}_p(F_{a,b})\) has the extension property if and only if \(a\leq p\). In particular, \(\mathcal{H}(F^{a,b})\) has the extension property if and only if \(a\leq 1\).
\end{itemize}
The same holds true for $F^\alpha _{a,b}$ instead of $F _{a,b}$, which can be seen by applying Proposition \ref{necessity multivariate case} and Theorem \ref{sufficiency multivariate case: new version}.

\end{example}

Next, we discuss the extension property for disjoint unions of cubes. Note that this class also covers the one-dimensional case of disjoint unions of compact intervals.

\begin{definition}\label{definition sequences}
Let $\mathcal{Q}$ be a disjoint, locally finite collection of cubes in $\R^d$. We define the following closed set in $\R^d$
$$
F_{\mathcal{Q}} := \bigcup_{Q \in \mathcal{Q}} Q.
$$
We write
$$
d_Q = \min_{Q' \in \mathcal{Q} \backslash \{Q\}} d(Q,Q'), \qquad Q \in \mathcal{Q}.
$$
Recall that, given a cube  \(Q\subseteq \mathbb{R}^d$, we denote its center by \(c(Q)\) and its side length by \(\ell(Q)\).
\end{definition}
Let $\mathcal{Q}$ be a disjoint, locally finite family of cubes in $\R^d$. Note that $\mathcal{E}(F_{\mathcal{Q}})$ always has the extension property, as follows from (see e.g.\ \cite[Theorem II]{Bierstone}). The following result says that \(\mathcal{K}_w(F_{\mathcal{Q}})\) has the extension property if the cubes in $\mathcal{Q}$ are sufficiently large with respect to $w$.
\begin{proposition}\label{sufficiency one-dimensional case}
Let $\mathcal{Q}$ be a disjoint, locally finite family of cubes in $\R^d$.  
If there are $c,L >0$ such that
\begin{equation}\label{bound on length}
\ell(Q)\geq ce^{-Lw(c(Q))}, \qquad\forall Q \in \mathcal{Q},
\end{equation}
then \(\mathcal{K}_w(F_{\mathcal{Q}})\) has the extension property.
\end{proposition}
\begin{proof}
We use Corollary \ref{cone condition-easy}. Note that \(\partial F_{\mathcal{Q}}=\bigcup_{Q \in \mathcal{Q}} \partial Q\). There are $\delta, S >0$ such that, for all $Q \in \mathcal{Q}$ and $x \in \partial Q$, there is $R_{x} \in \operatorname{O}(d)$ with
$$
x+ R_{x}\Delta_1(\delta \ell_Q, S) \subseteq Q \subseteq F_{\mathcal{Q}}.
$$
Condition \eqref{bound on length} implies that there are $c,M >0$ such that, for all $Q \in \mathcal{Q}$ with $\ell_Q \leq 1$,
\begin{equation}\label{condition on ell}
\ell(Q) \geq ce^{-Mw(x)}, \qquad \forall x \in \partial Q.
\end{equation}
On the other hand, \eqref{condition on ell} is trivially satisfied if \(l_Q>1\).
 Corollary \ref{cone condition-easy} now gives the result.
\end{proof}
    {


Next, we show that \eqref{bound on length}  is also sufficient for $\mathcal{K}_w(F_\mathcal{Q})$ to have the extension property if the cubes in $\mathcal{Q}$ do not lie too close to each other with respect to $w$.

\begin{theorem}\label{necessity one-dimensional case}
Let $\mathcal{Q}$ be a disjoint, locally finite family of cubes in $\R^d$. Assume that there $a,R >0$ such that
 \begin{equation}\label{bound on delta_i}
 d_Q \geq ae^{-Rw(c(Q))}, \qquad \forall Q \in \mathcal{Q}.
    \end{equation}
Then, $\mathcal{K}_w(F_\mathcal{Q})$ has the extension property if and only if there are $c,L >0$ such that
\eqref{bound on length} holds for all $Q \in \mathcal{Q}$.
\end{theorem}
    \begin{proof}
  By Proposition \eqref{sufficiency one-dimensional case}, the condition \eqref{bound on length} is sufficient. We now show that it is also necessary.  For $Q \in \mathcal{Q}$, we write $c(Q) = (c_1, \ldots, c_d)$ and $\varepsilon_Q = \min\{ 1, d_Q/2\}$. We also consider the affine hyperplane
  $$
  H_Q = \{ x \in \R^d \mid x_1 = c_1 - \frac{\ell(Q)}{2} \}
  $$
 and the point
 $$
 c'(Q) = ( c_1 - \frac{\ell(Q)}{2}, c_2, \ldots, c_d) \in H_Q.
 $$
By Theorem \ref{hyperplane theorem}, there are $c,M,r >0$ such that, for all $Q \in \mathcal{Q}$ with $\ell(Q) \leq 1$,
 \[\ell(Q)=\sup_{x\in Q}d(x,H_Q)\geq \sup_{x\in F_{\mathcal{Q}}\cap \overline{B}(c'(Q),\varepsilon_Q)}d(x,H_Q)\geq ce^{-Mw(c'(Q))} \varepsilon_Q^r \geq ce^{-(A_{1/2}M+Rr)w(c(Q))}.\]

    \end{proof}
Finally, we show that the strong extension property  genuinely depends on the weight function under consideration in the following sense. 
\begin{theorem}\label{strong extension depends on weight}
    Let \(w_1\) and \(w_2\) be two weight functions with \(w_1\not \preccurlyeq w_2\). 
There exists a closed set \(F\subsetneq \mathbb{R}^d\) such that \(\mathcal{K}_{w_1}(F)\) has the strong extension property, but \(\mathcal{K}_{w_2}(F)\) does not. 
\end{theorem}
\begin{proof}
Consider the disjoint, locally finite family of cubes
$$
\mathcal{Q} = \{  i + [-e^{-w_1(i)}/4,e^{-w_1(i)}/4]^d \mid i \in \Z^d\}.
$$
Then, $\ell(Q) =e^{-w_1(i)}/2$ and $d_Q \geq 1/2$ for all $Q \in \mathcal{Q}$. Hence, by Theorem \ref{necessity one-dimensional case},  \(\mathcal{K}_{w_1}(F_{\mathcal{Q}})\) has the extension property. Now suppose that  \(\mathcal{K}_{w_2}(F_{\mathcal{Q}})\) also has the extension property.  Another application of  Theorem \ref{necessity one-dimensional case} would give that there are $L, c >0$ such that
$$
e^{-w_1(i)}\geq ce^{-Lw_2(i)}, \qquad \forall i \in \Z^d.
$$
Since for every \(x\in\mathbb{R}^d\), there is \(i\in\mathbb{Z}^d\) with \(\lvert x-i\rvert\leq \sqrt{d}/2\), this would imply that there are $C,D >0$ such that
$$
w_1(x) \leq D w_2(x) + \log C, \qquad \forall x \in \R^d,
$$
a contradiction.
\end{proof}

Theorem \ref{strong extension depends on weight} allows us to prove the converse of Theorem \ref{connection-2}.
\begin{corollary}
 Let \(w_1\) and \(w_2\) be two weight functions. Then, \(w_1\preccurlyeq w_2\) 
 if and only if, for all closed sets $F \subsetneq \R^d$,
 \[  \mbox{\(\mathcal{K}_{w_1}(F)\) has the extension property \(\implies\) \(\mathcal{K}_{w_2}(F)\) has the extension property}.\] 
\end{corollary}
\begin{proof}
This follows from Theorems  \ref{connection-2} and \ref{strong extension depends on weight},
\end{proof}
\begin{remark}
Let \(w_1\) and \(w_2\) be two weight functions. Then, \(w_1\preccurlyeq w_2\) 
if and only if $\mathcal{K}_{w_2}(\R^d) \subseteq \mathcal{K}_{w_1}(\R^d)$ , as follows from \cite[Theorem 1]{DN} with $\varphi(x) = x$. 
\end{remark}


\begin{thebibliography}{99}
\bibitem{Bierstone} E.~Bierstone, \emph{Extension of Whitney fields from subanalytic sets}, Invent.~ Math.~ \textbf{46} (1978), 277--300.
\bibitem{Bierstone survey} E.~Bierstone, \emph{Differentiable functions}, Bol.~Soc.~Bras.~Mat.~\textbf{11} (1980), 139--190.
\bibitem{Bierstone-Milman} E.~Bierstone, P.~D.~ Milman, \emph{Semianalytic and subanalytic sets}, Inst. Hautes Études Sci. Publ. Math.  \textbf{67} (1988), 5--42.
\bibitem{DN}  A.~Debrouwere, L.~Neyt, \emph{A note on composition operators between weighted spaces of smooth functions}, in: U.~K\"ahler, M.~Reissig, I.~Sabadini, J.~Vindas (eds.), Analysis, Applications, and Computations, Trends Math., Birkh\"auser, Cham, (2023), 429--438.
\bibitem{Frerick} L.~Frerick, \emph{Extension operators for spaces of infinite differentiable Whitney jets}, J.~Reine Angew.~Math.~ \textbf{602} (2007), 123--154.
\bibitem{Tame extension operators} L.~Frerick, E.~Jordá, J.~Wengenroth,\emph{Tame linear extension operators for smooth Whitney functions}, J.~Funct.~Anal.~ \textbf{261} (2011), 591--603.
\bibitem{No loss of derivatives} L.~Frerick, E.~Jordá, J.~Wengenroth, \emph{Whitney extension operators without loss of derivatives}, Rev.~Mat.~Iberoam.~ \textbf{32} (2016), 377--390.
\bibitem{Hasumi} M.~Hasumi, \emph{Note on the \(n\)-dimensional tempered ultra-distributions}, Tohoku Math.~J.~\textbf{13} (1964), 94--104.
 \bibitem{HormanderI} L.~H\"ormander, \emph{The analysis of linear partial differential operators, Volume I}, Springer-Verlag, Berlin (2003).
 \bibitem{G-S} I.~M.~Gelfand, G.~E.~Shilov, \emph{Generalized functions. Vol. 2: Spaces of fundamental and generalized
functions}, Academic Press, New York-London, 1968.
 \bibitem{G-S3} I.~M.~Gelfand, G.~E.~Shilov, \emph{Generalized functions. Vol. 3: Theory of differential equations}, Academic Press, New York-London, 1967.
 \bibitem{Goncharov} A.~P.~Goncharov, M.~Kocatepe, \emph{Isomorphic classification of the spaces of Whitney functions}, Michigan Math.~ J.~ \textbf{44} (1997), 555--577.
 \bibitem{Prangoski} J.~Jaksi\'c, P.~Prangoski, \emph{Extension theorem of Whitney type for \(\mathcal{S}(\mathbb{R}_+^{d})\) by use of the kernel theorem}, Publ.~Inst.~Math.~ (N.~S.)  \textbf{99(113)} (2016), 59--65. 
 \bibitem{Malgrange} B.~Malgrange, \emph{Ideals of differentiable functions}, Tata Inst.~Fundam.~Res.~Stud.~Math.~ \textbf{3} (1967).
\bibitem{Meise-Vogt} R.~Meise, D.~Vogt, \emph{Introduction to functional analysis}, Oxford Univ. Press (1997).
\bibitem{Mityagin} B.~S.~Mityagin, \emph{Approximate dimension and bases in nuclear spaces}, Russ.~ Math.~ Surv.~ \textbf{16} (1961), 59--127.
\bibitem{Rainer II} A.~Rainer, \emph{Arc-smooth functions on closed sets}, Compos.~Math.~ \textbf{155} (2019), 645--680.
\bibitem{S-Z}G.~Sampson, Z.~Zielezny, \emph{Hypoelliptic convolution equations in $K'_p$, $p > 1$}, Trans. Amer. Math. Soc. \textbf{223} (1976), 133--154.
\bibitem{Seeley} R.~T.~Seeley, \emph{Extension of \(C^{\infty}\) functions defined in a half space}, Proc.~Math.~Soc.~ \textbf{15} (1964), 625--626.
\bibitem{Shvartsman1} P.~Shvartsman, \emph{Sobolev \(W^1_p\)-spaces on closed subsets of \(\mathbb{R}^n\)}, Adv.~Math.~ \textbf{220} (2009), 1842--1922.
\bibitem{Shvartsman2} P.~Shvartsman, \emph{Whitney-type extension theorems for jets generated by Sobolev functions}, Adv.~Math.~ \textbf{313} (2017), 379--469.
\bibitem{Stein} E.~M.~Stein, \emph{Singular integrals and differentiability properties of functions}, Princeton Math.~Ser., Princeton (1970).
\bibitem{Tidten} M.~Tidten, \emph{Fortsetzungen von $C^\infty$-Funktionen, welche auf einer abgeschlossenen Menge in $\mathbb{R}^n$ definiert sind}, Manuscr. Math. \textbf{27} (1979), 291--312.
\bibitem{Vladimirov} V.~S.~Vladimirov, Yu.~N.~Drozzinov, B.~I.~Zavialov, \emph{Tauberian theorems for generalized functions}, Math.~Publ.~ \textbf{10} (1988).
 \bibitem{Vogt1983} D.~Vogt, \emph{Sequence space representations of spaces of test functions and distributions}, pp. 405--443 in: \emph{Functional analysis, holomorphy, and approximation theory}
 Lect. Notes Pure Appl. Math. \textbf{83} (1983).
 
 \bibitem{Vogt Ext^1} D.~Vogt, \emph{On the functors \(\operatorname{Ext}^1(E,F)\) for Fréchet spaces}, Studia Math.~ \textbf{85} (1987), 163--197.
 
\bibitem{wengenroth2003derived} J.~Wengenroth, \emph{Derived functors in functional analysis}, Springer-Verlag, Berlin (2003).
\bibitem{Whitney} H.~Whitney, \emph{Analytic extensions of differentiable functions defined in closed sets}, Trans.~Amer.~Math.~Soc.~ \textbf{36} (1934), 63--89.
\end{thebibliography}
\end{document}